\documentclass[11pt,letterpaper]{article}
\usepackage[T1]{fontenc}
\usepackage{lmodern}
\usepackage[margin=1.01in,top=.98in,bottom=.97in,headheight=23pt,headsep=17pt,footskip=29pt]{geometry}
\usepackage{amsmath,amssymb,amsthm,mathtools,bm,microtype,booktabs}
\usepackage{xcolor,tikz,fancyhdr,caption,graphicx,placeins}
\usetikzlibrary{arrows.meta,calc,plotmarks}
\usepackage{hyperref}
\ifdefined\LocalFontMaps
\pdfmapfile{+lm.map}\pdfmapfile{+cm.map}\pdfmapfile{+symbols.map}
\fi
\definecolor{Ink}{HTML}{17324B}
\definecolor{Sea}{HTML}{007567}
\definecolor{Rust}{HTML}{AE481E}
\definecolor{Blue}{HTML}{245B99}
\definecolor{Dim}{HTML}{45586B}
\definecolor{Hair}{HTML}{B5C8D3}
\hypersetup{colorlinks=true,linkcolor=Blue,citecolor=Sea,urlcolor=Blue,
pdftitle={Critical Convergence and Transition Laws for Tyler and Sinkhorn Iterations},pdfauthor={Mark H. Holmes},pdfsubject={Critical asymptotics of Tyler and Sinkhorn iterations}}
\renewcommand{\headrule}{\hbox to\headwidth{\color{Hair}\leaders\hrule height .5pt\hfill}}
\fancypagestyle{first}{\fancyhead{}\renewcommand{\headrule}{}}
\newtheorem{theorem}{Theorem}[section]
\newtheorem{lemma}[theorem]{Lemma}
\newtheorem{corollary}[theorem]{Corollary}
\newtheorem{proposition}[theorem]{Proposition}
\newtheorem{conjecture}[theorem]{Conjecture}
\numberwithin{equation}{section}
\newcommand{\RR}{\mathbb R}
\newcommand{\AAc}{\mathbf A}
\newcommand{\II}{\mathbf I}

\newcommand{\LL}{\mathbf L}
\newcommand{\av}{\mathbf a}
\newcommand{\bv}{\mathbf b}
\newcommand{\pv}{\mathbf p}
\newcommand{\rv}{\mathbf r}
\newcommand{\xv}{\mathbf x}
\newcommand{\zv}{\mathbf z}

\newcommand{\gv}{\mathbf g}
\newcommand{\hv}{\mathbf h}
\newcommand{\one}{\mathbf 1}
\newcommand{\tv}{\bm\theta}
\newcommand{\tr}{^{\mathsf T}}
\newcommand{\sig}{\bm\Sigma}
\newcommand{\first}{\Delta\LL}
\DeclareMathOperator{\trace}{tr}
\DeclareMathOperator{\diag}{diag}
\DeclareMathOperator{\rank}{rank}
\DeclareMathOperator*{\argmin}{arg\,min}
\DeclareMathOperator{\artanh}{arctanh}
\DeclareMathOperator{\csch}{csch}
\newcommand{\topic}[1]{\par\medskip\noindent{\bfseries\color{Ink}#1}\enspace}
\theoremstyle{definition}
\newtheorem{exenv}{Example}
\newenvironment{example}[1][]{\begin{exenv}[#1]\pushQED{\qed}}{\popQED\end{exenv}}
\begin{document}
\thispagestyle{first}
\noindent{\fontsize{21}{25}\selectfont\bfseries\color{Ink}Critical Convergence and Transition Laws\\[2pt]for Tyler and Sinkhorn Iterations\par}
\vspace{8pt}
\noindent{\large\bfseries Mark H. Holmes}\par
\noindent Rensselaer Polytechnic Institute\par
\vspace{2pt}
\noindent{\color{Hair}\rule{\linewidth}{.75pt}}\par

\noindent\textbf{Abstract.} Balancing iterations can converge very slowly when their limiting weights become singular. For Tyler's iteration at a unique critical subspace we determine the leading scatter error and a common, explicit logarithmic coefficient for the scatter, leverages and fitting operator. The leverage deficit is asymptotic to $d(m-d)/(mk)$, where $d$ is the critical dimension and $m$ the ambient dimension. A transverse perturbation of size $\sigma$ restores geometric convergence. We establish a transition law uniform in the iteration index: the profile on the scale $k\sigma$ is displaced in time by the critical logarithmic coefficient. For two connected Sinkhorn blocks with arbitrary positive marginals of matching block masses, the same analysis gives the exact leading and logarithmic marginal-error coefficients and the crossover when entries of size $\sigma^2$ open a zero block. In scale-invariant least squares, the perturbed limiting fit can jump by order one even as the scatter converges continuously. Early stopping and deficit extrapolation quantify how to recover the unperturbed fit.


\section{Introduction and main results}\label{sec:introduction}
At the boundary of exact scalability, balancing algorithms may approach their target only through diverging relative weights. In Tyler's iteration the limiting scatter can become singular; in Sinkhorn scaling initially positive entries can vanish. We determine the rate at which this boundary is approached and how the iteration changes when a small perturbation restores exact scalability.

Lerman and Zhang \cite[Theorem~4 and Sec.~V]{lz} establish singular convergence at the exact subspace recovery threshold but leave its rate open. To study this case, let the observations be nonzero vectors $\av_1,\ldots,\av_n\in\RR^m$ spanning $\RR^m$, and let $\AAc$ be the matrix with rows $\av_i\tr$. The observations need not be distinct; $N(E)$ denotes the number lying in a subspace $E$, counted with multiplicity. We assume that there exists a subspace $V$ of dimension $d$, with $0<d<m$, satisfying
\begin{equation}\label{eq:critical}
 \frac{N(V)}n=\frac{d}{m},\qquad
 \frac{N(E)}n<\frac{\dim E}m\quad
 (0<\dim E<m,\ E\ne V).
\end{equation}
We call $V$ the \emph{critical subspace}; its existence is assumed and its uniqueness follows from the strict inequalities. In the notation of \cite{lz}, the equality is $\delta_S=1$, where $\delta_S$ is the ratio of the number of observations per dimension inside $V$ to that outside. The inequalities express their uniqueness condition at this threshold.

Starting from a positive definite scatter matrix $\sig_0$, Tyler's iteration \cite{tyler} is
\begin{equation}\label{eq:tyler}
 \mathbf{G}_{k+1}=\sum_{i=1}^n\frac{\av_i\av_i\tr}{\av_i\tr\sig_k^{-1}\av_i},
 \qquad \sig_{k+1}=\frac{\mathbf{G}_{k+1}}{\trace \mathbf{G}_{k+1}} .
\end{equation}
For the asymptotic analysis it is convenient to work with a positive weight vector $\mathbf w_k$ and $\mathbf{D}_k=\diag(w_{k,i})$. The equivalent iteration is
\begin{equation}\label{eq:weights}
 \mathbf{G}_k=\AAc\tr \mathbf{D}_k\AAc,\qquad
 r_{k,i}=w_{k,i}\av_i\tr \mathbf{G}_k^{-1}\av_i,\qquad
 w_{k+1,i}=w_{k,i}/r_{k,i}.
\end{equation}
With $w_{1,i}=(\av_i\tr\sig_0^{-1}\av_i)^{-1}$ this reproduces \eqref{eq:tyler} under $\sig_k=\mathbf{G}_k/\trace \mathbf{G}_k$, since the scatter normalization affects all weights in the next step by the same factor. In what follows, however, any positive initial weight vector $\mathbf w_1$ is allowed.

The $r_{k,i}$ are the statistical leverage scores, i.e., the diagonal entries of the orthogonal projector onto the column space of $\mathbf{D}_k^{1/2}\AAc$. Their vector $\rv_k$ has entries summing to $m$, and balance corresponds to $\rv_k=\alpha\one$, where $\alpha=m/n$. To measure the approach to balance, let $I$ index the observations in $V$ and $O$ the remaining observations, and put
\[
 e=m-d,\quad n_I=|I|=\frac d\alpha,\quad
 n_O=|O|=\frac e\alpha,\qquad s=\frac1d+\frac1e .
\]
Since the combined leverage of the rows in $I$ cannot exceed their rank $d$, we measure departure from balance by the \emph{leverage deficit}
\begin{equation}\label{eq:tau}
 \tau_k=d-\sum_{i\in I}r_{k,i}=\sum_{i\in O}r_{k,i}-e .
\end{equation}
The second expression follows because the leverages sum to $m$.

The same weights define a fitting operator for an overdetermined system $\AAc\xv=\bv$ with arbitrarily scaled equations \cite{fits}:
\begin{equation}\label{eq:ls}
 \LL_k\bv=\argmin_{\xv\in\RR^m}\sum_i w_{k,i}(\av_i\tr\xv-b_i)^2,
 \qquad \LL_k=\mathbf{G}_k^{-1}\AAc\tr \mathbf{D}_k .
\end{equation}
In particular, $\rv_k=\diag(\AAc\LL_k)$. The scatter, leverages and fit depend on the same weights, and our first result shows that their errors share a common asymptotic structure. Its logarithmic coefficient is determined at separate balance of the row groups: let $\mathbf{S}_*$ be the normalized outside residual Gram matrix, $\gv$ the centered log-weight gradient of $\trace \mathbf{S}$, and $\mathbf{H}$ the Hessian of the two-block potential (see Sections~\ref{sec:coordinates}--\ref{sec:asymptotics}). With $\rho=\trace \mathbf{S}_*>0$, define
\begin{equation}\label{eq:kappa}
 \kappa=\frac1s\left(\frac{\trace(\mathbf{S}_*^2)+\gv\tr \mathbf{H}^{-1}\gv}{\rho^2}-\frac1d\right).
\end{equation}
\begin{theorem}[Critical rate and first correction]\label{th:main}
Suppose \eqref{eq:critical} holds. For each of $F=\sig,\rv,\tau,\LL$ and every positive start,
\begin{equation}\label{eq:main}
 F_k=F_*+\frac{\Delta F}k+
 \frac{\kappa\,\Delta F\log k+C_F}{k^2}
 +O\!\left(\frac{(\log k)^2}{k^3}\right).
\end{equation}
The limit, the nonzero coefficient $\Delta F$ and the common scalar $\kappa\ge0$ are independent of the start. The constant $C_F$ and the constant in the remainder may depend on the start. The range of $\sig_*$ is $V$ and the compression of $\Delta\sig$ to $V^\perp$ is positive definite. Moreover,
\begin{equation}\label{eq:constants}
 \tau_*=0,\quad \Delta\tau=\frac1s=\frac{d(m-d)}m,\qquad
 \rv_*=\alpha\one,\qquad
 (\Delta\rv)_i=
 \begin{cases}-1/(s n_I),&i\in I,\\ 1/(s n_O),&i\in O.\end{cases}
\end{equation}
The limits of the scatter and fit are given in \eqref{eq:limits}, their first corrections in \eqref{eq:delta}, and $\kappa$ in \eqref{eq:kappa}.
\end{theorem}

In particular, the scatter converges at the exact rate $1/k$ in any matrix norm, and $\tau_k\sim d(m-d)/(mk)$ has a dimension-only leading coefficient. The fitting operator converges at the same rate, although a particular response may cancel the leading term.

\paragraph{From criticality to geometric convergence.}
The proof of Theorem~\ref{th:main} reduces the iteration to a single slow weight ratio. Since equality in \eqref{eq:critical} is fragile, Section~\ref{sec:near} considers a transverse perturbation of size $\sigma$. Writing $t_k$ for the outside-to-inside relative weight scale and $q_k=\sigma/t_k$, Theorem~\ref{th:trans} gives, uniformly for $k\ge1$,
\[
 q_k=\phi(k\sigma)-\kappa\sigma\phi'(k\sigma)
              \log\!\big(\min\{k,\sigma^{-1}\}\big)+O(\sigma),
\]
where $\phi(x)=\sqrt{\rho/\beta}\tanh(s\sqrt{\rho\beta}\,x)$ and $\beta>0$ measures the strength of the transverse perturbation. The saddle-node normal form gives the leading transition from algebraic to geometric decay, while the \emph{same} $\kappa$ from \eqref{eq:kappa} determines a logarithmic time displacement, with a remainder uniform throughout the transition.

The same mechanism occurs in Sinkhorn scaling with arbitrary positive marginals. For a block-triangular matrix with two connected diagonal blocks of matched masses $M_I,M_O$, Corollary~\ref{cor:sink} gives the $\ell_1$ row-marginal error $2/(sk)+2\kappa\log k/(sk^2)+O(k^{-2})$, where $s=1/M_I+1/M_O$ and $\kappa$ is explicit. The first coefficient depends only on the masses, the second on the block entries. When entries of size $\varepsilon$ open the zero block, Corollary~\ref{cor:sinktrans} gives the transition profile and its logarithmic displacement on the scale $\varepsilon^{-1/2}$, as well as the closing spectral gap. The proof works directly with the Sinkhorn weights, without requiring the Tyler subspace condition.

The transition has a practical consequence for least squares: an arbitrarily small perturbation can change the limiting fit by order one, even though the limiting scatter is continuous. Section~\ref{sec:applications} shows how to approximate the unperturbed fitting operator by stopping early: balancing the critical error with the perturbation drift gives $k\asymp\sigma^{-1/2}$ and error $O(\sigma^{1/2})$. Extrapolating using two deficits improves this to error $O(\sigma^{2/3})$ for $k\asymp\sigma^{-1/3}$.

\paragraph{Relation to earlier work.}
For matrix scaling, the classical distinction between exact and asymptotic scalability \cite{sk,soules,achilles,knight} underlies the loss of geometric convergence. Qu et al.\ \cite[Proposition~3 and Appendix~F.5 of the arXiv version]{qu} derive an inverse-linear lower bound for a fading entry, and Wang \cite{wangearly,wang} establishes the sharp $O(1/k)$ marginal-error bound in the asymptotically scalable case. Wang's bound extends beyond two blocks; our contribution in the two-block setting is to determine the leading and logarithmic coefficients, and continue the asymptotics uniformly into the perturbed regime.

From a complexity perspective, He \cite{hedensity} establishes a density-dependent phase transition in worst-case iteration counts; his later work \cite{hegap} gives a global complexity bound $O((D+\log n+\log(1/\delta))/g)$ in terms of the scaling distance $D$, endpoint gap $g$, and marginal tolerance $\delta$ in the square case. In contrast, we study the asymptotic trajectory of an individual matrix family as its gap closes. Aristodemo and Gemignani \cite[Example~2.5]{ag} illustrate slow convergence for a nearly decomposable two-by-two family, for which the square-root closing of the local gap follows from the classical spectral rate. Our analysis extends to arbitrary connected diagonal blocks and describes the transient and its logarithmic displacement as well as the terminal rate.

A complementary singular-limit problem arises in Wang's low-entropy Sinkhorn dynamics \cite{wangdyn}, on a timescale inversely proportional to the regularization parameter. Our transition is instead on the scale of the inverse square root of the opening entry size; Section~\ref{sec:sinktrans} relates the two timescales when the opening is a Gibbs factor.

There are also numerous studies concerning the development and application of scaling and balancing methods to subspace recovery and related geometric problems. The density threshold for robust subspace recovery is studied by Hardt and Moitra \cite{hm}, Zhang \cite{zhang}, and Lerman and Zhang \cite{lz}; Barthe's characterization \cite{barthe} and the operator-scaling formulation of Franks and Moitra \cite{fm} connect Tyler's estimator to balancing. Our companion paper \cite[Theorem~5.1]{fits} establishes a rate dichotomy for the fitting operator and leverages; the scatter expansion, explicit coefficients and uniform perturbed law are the focus here. While spectral-gap analyses of scaling flows \cite{klr} concern the positive-gap regime, Hirai and Sakabe \cite{hs} relate escaping scaling flows to block decompositions. In a more general geometric setting, Haiden, Katzarkov, Kontsevich and Pandit \cite{hkkp} describe semistable quiver gradient flows through iterated weight filtrations and iterated logarithms, and Lam \cite{lam} proves a related filtration theorem for finite-dimensional moment-map flows. These continuous-flow results motivate the several-block conjecture with which we conclude the paper; our two-block theory treats the discrete iteration and its perturbation explicitly.

\section{Two balanced blocks and one scale ratio}\label{sec:coordinates}
Choose orthonormal coordinates in $V\oplus V^\perp$ and order the rows by $I,O$, so that
\begin{equation}\label{eq:blocks}
       \AAc=\begin{pmatrix}\mathbf{X}&0\\\mathbf{Y}&\mathbf{W}\end{pmatrix}.
\end{equation}
The rank of $\mathbf{X}$ is $d$, since otherwise its rows would lie in a subspace of dimension less than $d$ with at least $n_I$ observations. The rank of $\mathbf{W}$ is $e$ by full column rank of $\AAc$. In terms of row sets, \eqref{eq:critical} says
\begin{equation}\label{eq:sets}
 \rank\AAc_J>\alpha|J|\quad
  (\varnothing\ne J\subsetneq\{1,\ldots,n\},\ J\ne I),
 \qquad \rank\AAc_I=\alpha|I|.
\end{equation}
Indeed, apply \eqref{eq:critical} to the span of the rows in $J$, or count the rows lying in a specified subspace for the converse. For a proper subset of $I$ spanning $V$, strictness follows from $|J|<n_I$. For a set spanning $\RR^m$, strictness follows from $|J|<n$.

Call a full column rank $N$ by $p$ matrix $\mathbf{R}$ \emph{strict} if $\rank \mathbf{R}_J>(p/N)|J|$ for every nonempty proper row set. Both $\mathbf{X}$ and $\mathbf{W}$ are strict. For $\mathbf{W}$ apply \eqref{eq:sets} to $I$ together with the selected outside rows. Also $\rank[\,\mathbf{Y}\ \mathbf{W}\,]>e$ by taking $J=O$. Conversely, these three facts with the indicated counts and dimensions imply \eqref{eq:sets}, since the rank of any row set is at least the sum of its inside rank and its projected outside rank.

\subsection{Balancing on a face of a basis polytope}\label{sec:polytope}
For positive $\mathbf{D}$, the matrix $\mathbf U=\mathbf{D}^{1/2}\AAc(\AAc\tr \mathbf{D}\AAc)^{-1/2}$ has orthonormal columns and squared row norms $r_i$. Row normalization to squared norm $\alpha$ followed by column orthonormalization yields \eqref{eq:weights} up to common scale and a right orthogonal factor \cite{fm}. Let $\mathcal B$ be the set of nonsingular $m$-row bases $J$. Edmonds's matroid basis-polytope characterization \cite{edmonds,hm,aaks} gives
\[
 \operatorname{conv}\{\mathbf 1_J:J\in\mathcal B\}
 =\{\mathbf{v}\ge0:\textstyle\sum_i v_i=m,\ \sum_{i\in E} v_i\le\rank\AAc_E\ \text{for all }E\}.
\]
For log weights $u_i=\log w_i$, the Cauchy--Binet formula gives a probability distribution on the bases:
\begin{equation}\label{eq:basisprob}
 \pi_J(\mathbf{u})=\frac{(\det\AAc_J)^2\exp(\sum_{i\in J}u_i)}
                 {\det(\AAc\tr\diag(e^{u_i})\AAc)},\qquad
 \rv=\sum_{J\in\mathcal B}\pi_J(\mathbf{u})\mathbf 1_J .
\end{equation}
The second identity follows by differentiating the log determinant. Hence leverage balancing is a marginal-matching problem for a finite exponential family. Under \eqref{eq:sets} the marginal target $\alpha\one$ lies on the face $\sum_{i\in I} v_i=d$. The face bases split into bases of $\mathbf{X}$ and $\mathbf{W}$, and their determinant squares factor. Bases off the face exist by $\rank[\,\mathbf{Y}\ \mathbf{W}\,]>e$ and have positive probability at finite weights. Thus the target cannot be attained at finite weights, just as in matrix scaling with lost support.
\subsection{A fact about a strict block}\label{sec:coord}
For a full column rank $\mathbf{R}$, let $\mathbf{u}$ be the vector of log weights, $\bm{\Omega}=\diag(e^{u_i})$ and $\alpha_R=p/N$. Define
\[
 \mathcal D_R(\mathbf{u})=\log\det(\mathbf{R}\tr\bm{\Omega} \mathbf{R})-\alpha_R\sum_i u_i .
\]
Adding a constant to all $u_i$ leaves $\mathcal D_R$ unchanged. Write $\mathbf{Q}$ for the orthogonal projector onto $\operatorname{col}(\bm{\Omega}^{1/2}\mathbf{R})$ and $\mathbf{r}=\diag \mathbf{Q}$.

\begin{lemma}\label{lem:strict}
For every such $\mathbf{R}$,
\begin{equation}\label{eq:cov}
 \nabla\mathcal D_R=\mathbf{r}-\alpha_R\one,\qquad
 0\preceq\nabla^2\mathcal D_R=\diag(\mathbf{r})-\mathbf{Q}\circ \mathbf{Q}\preceq\diag(\mathbf{r}),
\end{equation}
where $\circ$ denotes entrywise multiplication. If $\mathbf{R}$ is strict, $\mathcal D_R$ is coercive on $\one^\perp$ and its Hessian there is positive definite. There is a unique centered vector of log weights for which $\mathbf{r}=\alpha_R\one$.
\end{lemma}
\begin{proof}
Differentiating the log determinant gives the first two identities. To see the lower bound, expand the determinant by Cauchy--Binet,
\[
 \det(\mathbf{R}\tr\bm{\Omega} \mathbf{R})=\sum_{J:\,|J|=p}(\det \mathbf{R}_J)^2
                                   \exp\!\left(\sum_{i\in J}u_i\right).
\]
Normalize the summands to probabilities. The Hessian is the covariance matrix of the indicator vector of $J$, hence positive semidefinite. The upper bound follows since $\mathbf{Q}\circ \mathbf{Q}$ is a Gram matrix of tensor products of vectors whose Gram matrix is $\mathbf{Q}$.

For a nonconstant vector $\mathbf{v}$, order the rows so that $v_1\ge\cdots\ge v_N$ and retain each row that increases the rank. The resulting basis $J$ contains $\rank \mathbf{R}_{1:j}$ of the first $j$ rows. Summation by parts gives
\[
 \sum_{i\in J}v_i-\alpha_R\sum_i v_i
 =\sum_{j=1}^{N-1}(v_j-v_{j+1})(\rank \mathbf{R}_{1:j}-\alpha_R j)>0 .
\]
Applying the argument to $-\mathbf{v}$ gives a basis with the opposite inequality. Both have positive probability, so the variance in direction $\mathbf{v}$ is positive. On the centered unit sphere the maximum of the left side over bases has a positive minimum by compactness. The corresponding summand in the determinant gives a linear lower bound for $\mathcal D_R(\mathbf{u})$ in $\|\mathbf{u}\|$, up to an additive constant. This proves existence and uniqueness of a minimum on $\one^\perp$. The gradient sums to zero, so it vanishes there.
\end{proof}

At balance the centered log-weight derivative is $(\mathbf{Q}\circ \mathbf{Q})/\alpha_R$, a contraction by the Hessian bound. The two blocks retain just one unconstrained relative-scale direction after common scaling is removed.
\subsection{The determinant and the deficit}
Remove the common scale by writing the weights as
\[
 \mathbf{D}=\diag(\bm{\Omega}_I,t\bm{\Omega}_O),\qquad
 \bm{\Omega}_T=\diag(e^{\theta_i}:i\in T),\quad
 U=\{\tv:\ \textstyle\sum_I\theta_i=\sum_O\theta_i=0\},\quad \tv\in U.
\]
Thus $t$ is the geometric mean of the outside weights divided by that of the inside weights. Denote the orthogonal projection onto $U$ by $\Pi_U$. Put
\[
 \mathbf{G}_X=\mathbf{X}\tr\bm{\Omega}_I \mathbf{X},\quad \mathbf{B}=\mathbf{Y}\tr\bm{\Omega}_O \mathbf{Y},\quad
 \mathbf{C}=\mathbf{W}\tr\bm{\Omega}_O \mathbf{W},\quad \mathbf{Z}=\mathbf{W}\tr\bm{\Omega}_O \mathbf{Y},
\]
\[
 \mathbf{R}_X=\bm{\Omega}_I-\bm{\Omega}_I \mathbf{X} \mathbf{G}_X^{-1}\mathbf{X}\tr\bm{\Omega}_I,\qquad
 \mathbf{R}_W=\bm{\Omega}_O-\bm{\Omega}_O \mathbf{W} \mathbf{C}^{-1}\mathbf{W}\tr\bm{\Omega}_O.
\]
The matrices depend on $\tv$. The residual matrix $\mathbf{R}_W$ satisfies $\mathbf{v}\tr \mathbf{R}_W\mathbf{v}=\min_{\mathbf y}\|\bm{\Omega}_O^{1/2}(\mathbf{v}-\mathbf{W}\mathbf{y})\|^2$, and likewise for $\mathbf{R}_X$. In particular
\[
 \mathbf{S}=\mathbf{G}_X^{-1/2}(\mathbf{B}-\mathbf{Z}\tr \mathbf{C}^{-1}\mathbf{Z})\mathbf{G}_X^{-1/2}
   =\mathbf{G}_X^{-1/2}\mathbf{Y}\tr \mathbf{R}_W\mathbf{Y} \mathbf{G}_X^{-1/2}\succeq0 .
\]
It is nonzero for every $\tv$ since $\rank[\,\mathbf{Y}\ \mathbf{W}\,]>e$. Taking a Schur complement gives
\begin{equation}\label{eq:det}
 \mathbf{G}=\begin{pmatrix}\mathbf{G}_X+t\mathbf{B}&t\mathbf{Z}\tr\\t\mathbf{Z}&t\mathbf{C}\end{pmatrix},
 \qquad \det \mathbf{G}=t^e\det \mathbf{C}\det \mathbf{G}_X\det(\II+t\mathbf{S}).
\end{equation}
Since $\alpha n_O=e$, the factor $t^e$ cancels in $\mathcal D_{\AAc}(\log \mathbf{w})$. In these coordinates
\begin{align}
 \mathcal D(\tv,t)&=\mathcal D_0(\tv)+\log\det(\II+t\mathbf{S}),\qquad
 \mathcal D_0=\log\det \mathbf{G}_X+\log\det \mathbf{C}, \label{eq:potential}\\
 \Pi_U\rv&=\nabla_U\mathcal D,\qquad
 \tau=t\partial_t\mathcal D=t\trace[\mathbf{S}(\II+t\mathbf{S})^{-1}]>0\quad(t>0).
 \label{eq:rho}
\end{align}
The formula for $t\partial_t\mathcal D$ follows by increasing all outside log weights equally. Their total leverage excess is $\tau$. These identities extend the leverages smoothly to $t=0$, since their group sums are $d-\tau$ and $e+\tau$.

\subsection{Convergence to the boundary}
Let $\tv_*$ be the unique minimizer of $\mathcal D_0$ on $U$, obtained by balancing $\mathbf{X}$ and $\mathbf{W}$ separately using Lemma~\ref{lem:strict}. A subscript $*$ on a block denotes evaluation there.

\begin{lemma}\label{lem:converge}
For every positive initial weight vector, $\tv_k\to\tv_*$, $t_k\to0$ and $\rv_k\to\alpha\one$.
\end{lemma}
\begin{proof}
Use the equivalent update $w_i^+=\alpha w_i/r_i$. Then
$\trace(\mathbf{G}^{-1/2}\mathbf{G}^+\mathbf{G}^{-1/2})=\sum_i\alpha=m$. The arithmetic-geometric mean inequality gives $\det \mathbf{G}^+\le\det \mathbf{G}$. Consequently
\[
 \mathcal D^+-\mathcal D
       \le \alpha\sum_i\log(r_i/\alpha)\le0 ,
\]
with equality in the last inequality only at $r_i=\alpha$ for all $i$. The potential is bounded below by \eqref{eq:potential}. The logarithmic sum tends to zero, and compactness of the closed leverage simplex forces $\rv_k\to\alpha\one$.

Coercivity of $\mathcal D_0$ bounds $\tv_k$. On that compact set $\trace \mathbf{S}$ is bounded away from zero. Since $\det(\II+t\mathbf{S})\ge1+t\trace \mathbf{S}$, the scales $t_k$ are bounded above. Now $\tau_k\to0$ in \eqref{eq:rho} forces $t_k\to0$. Each accumulation point of $\tv_k$ is stationary for $\mathcal D_0$ on $U$ and hence equals $\tv_*$.
\end{proof}

For a strict design the same descent argument and Lemma~\ref{lem:strict} give convergence of the globally centered log weights to the unique balancing vector. We use this observation for perturbed data in Section~\ref{sec:law}.

To extend the fit to $t=0$, divide the last $e$ normal equations by $t$. The result is
\begin{equation}\label{eq:tri}
 \begin{pmatrix}\mathbf{G}_X+t\mathbf{B}&t \mathbf{Z}\tr\\ \mathbf{Z}&\mathbf{C}\end{pmatrix}\LL(\tv,t)
 =\begin{pmatrix}\mathbf{X}\tr\bm{\Omega}_I&t\mathbf{Y}\tr\bm{\Omega}_O\\0&\mathbf{W}\tr\bm{\Omega}_O\end{pmatrix}.
\end{equation}
The coefficient matrix at zero is invertible. Thus $\LL$ and $\sig=\mathbf{G}/\trace \mathbf{G}$ are smooth up to $t=0$ and
\begin{equation}\label{eq:limits}
 \sig_*=\frac{\diag(\mathbf{G}_{X,*},0)}{\trace \mathbf{G}_{X,*}},\qquad
 \LL_*\bv=\binom{\mathbf{u}_0}{\mathbf{v}_0},\quad
 \begin{aligned}
 \mathbf{u}_0&=\mathbf{G}_{X,*}^{-1}\mathbf{X}\tr\bm{\Omega}_{I,*}\bv_I,\\
 \mathbf{v}_0&=\mathbf{C}_*^{-1}\mathbf{W}\tr\bm{\Omega}_{O,*}(\bv_O-\mathbf{Y}\mathbf{u}_0).
 \end{aligned}
\end{equation}
The first fit uses the observations in $V$. The second fits the remaining residuals in the complementary coordinates. This order of operations survives even though the relative weight of the outside rows tends to zero.
\section{Reduction to one scalar recurrence}\label{sec:asymptotics}
Set $\zv=\tv-\tv_*$ and let a superscript $+$ indicate one update. Taking logs in \eqref{eq:weights} gives
\begin{equation}\label{eq:update}
 \zv^+=f(\zv,t)=\zv-\Pi_U\log\rv,\qquad
 t^+=g_0(\zv,t)=t\exp\ell,\qquad
 \ell=\overline{\log \mathbf{r}}_I-\overline{\log \mathbf{r}}_O,
\end{equation}
where bars denote group means. The leverages are evaluated at $(\tv_*+\zv,t)$. These functions are smooth near $(0,0)$ by \eqref{eq:rho}, since all limiting leverages are $\alpha>0$. In particular $t_{k+1}/t_k\to1$. The derivative in the centered directions at the limit is
\begin{equation}\label{eq:H}
 \mathbf{H}=\nabla_U^2\mathcal D_0(\tv_*),\qquad
 \mathbf{B}_0=f_{\zv}(0,0)=\II-\mathbf{H}/\alpha,\qquad \|\mathbf{B}_0\|_2<1.
\end{equation}
Indeed $0\prec \mathbf{H}\preceq\alpha\II$ on $U$ by Lemma~\ref{lem:strict}. Thus the relative weights within the two groups contract locally, whereas the scale ratio has derivative one.

\subsection{Eliminating the centered variables}
\begin{lemma}\label{lem:jets}
For each fixed integer $j\ge1$ there is a polynomial $\mathbf p_j(t)$ in $U$ of degree at most $j$, independent of the start and with $\mathbf p_j(0)=0$, such that
\begin{equation}\label{eq:invar}
 \zv_k=\mathbf p_j(t_k)+O(t_k^{j+1}),\qquad
 f(\mathbf p_j(t),t)-\mathbf p_j(g_0(\mathbf p_j(t),t))=O(t^{j+1}).
\end{equation}
\end{lemma}
\begin{proof}
Start with $\mathbf p_0=0$. If the coefficient of $t^j$ in the second expression for $\mathbf p_{j-1}$ is $\mathbf d_j$, adding $\mathbf v_j t^j$ to $\mathbf p_{j-1}$ changes it to
$\mathbf d_j+(\mathbf{B}_0-\II)\mathbf v_j$. Indeed $g_0(\mathbf p_{j-1}(t),t)=t+O(t^2)$, and $(g_0)_{\zv}=O(t)$, so the change in its argument only affects higher orders. Taking $\mathbf v_j=(\II-\mathbf{B}_0)^{-1}\mathbf d_j$ determines the next coefficient uniquely.

For fixed $j$, the derivative in $\zv$ of $f(\zv,t)-\mathbf p_j(g_0(\zv,t))$ at the origin is $\mathbf{B}_0$. On a sufficiently small neighborhood its norm is at most $\eta<1$. Lemma~\ref{lem:converge} puts the orbit there eventually. For $\epsilon_k=\|\zv_k-\mathbf p_j(t_k)\|_2$ the mean value inequality gives
\[
 \epsilon_{k+1}\le\eta\epsilon_k+C_j t_k^{j+1}.
\]
Divide by $t_{k+1}^{j+1}$. Since $t_k/t_{k+1}\to1$, the new coefficient of $\epsilon_k/t_k^{j+1}$ is eventually bounded strictly below one. The resulting sequence is bounded, as asserted.
\end{proof}

Write $\rho(\tv)=\trace \mathbf{S}(\tv)$ and $\rho=\rho(\tv_*)>0$ when there is no argument. Set
\begin{equation}\label{eq:first}
 \gv=\nabla_U\rho(\tv_*),\qquad
 \pv=-\mathbf{H}^{-1}\gv,\quad a=s\rho,\quad c=1/a,\quad \hv=c\pv .
\end{equation}
By \eqref{eq:potential},
$\Pi_U\rv=\mathbf{H}\zv+t\gv+O((\|\zv\|+t)^2)$. To first order $\Pi_U\log\rv=\Pi_U\rv/\alpha$. Therefore the equation for $\mathbf p_1$ in Lemma~\ref{lem:jets} gives $\mathbf p_1(t)=t\pv$ and along the orbit
\begin{equation}\label{eq:theta}
 \zv=t\pv+O(t^2),\qquad \Pi_U\rv=O(t^2).
\end{equation}
All rows in a group have the same leverage to first order, although their individual weights may differ substantially.

\subsection{The second coefficient and the logarithm}
Expanding the trace formula in \eqref{eq:rho} along \eqref{eq:theta} gives
\begin{equation}\label{eq:second}
 \tau=\rho t-bt^2+O(t^3),\qquad
 b=\trace(\mathbf{S}_*^2)+\gv\tr \mathbf{H}^{-1}\gv .
\end{equation}
The two terms in $b$ have different origins. The first comes from expanding $(\II+t\mathbf{S})^{-1}$ with fixed weights. The second measures the change of the weights within each group.

The group means of $\mathbf{r}$ are $\alpha(1-\tau/d)$ and $\alpha(1+\tau/e)$. The difference between a mean of logarithms and the logarithm of the mean is $O(t^4)$ here, because the centered deviations in \eqref{eq:theta} are $O(t^2)$ and sum to zero. Consequently
\[
 \ell=-s\tau-\tfrac12(d^{-2}-e^{-2})\tau^2+O(t^3).
\]
Substitution into $(e^{-\ell}-1)/t$ yields
\begin{equation}\label{eq:clock}
 \frac1{t^+}-\frac1t=a-a^2\kappa t+O(t^2),
\end{equation}
with $\kappa$ given by \eqref{eq:kappa}.
In particular $\kappa\ge0$ by $\trace(\mathbf{S}_*^2)\ge(\trace \mathbf{S}_*)^2/d$.

\begin{proof}[Proof of Theorem~\ref{th:main}]
Equation~\eqref{eq:clock} first gives $1/t_k\sim ak$ by averaging the increments, and then $1/t_k=ak+O(\log k)$ by summing them. It follows that $t_k=c/k+O((\log k)/k^2)$. Substituting once more gives
\[
 \frac1{t_{k+1}}-\frac1{t_k}=a-\frac{a\kappa}k+O((\log k)/k^2).
\]
After subtracting the increments of $ak-a\kappa\log k$, the remainder is summable, with tail $O((\log k)/k)$. Hence for a constant $C_{\rm in}$,
\begin{equation}\label{eq:phase}
 \frac1{t_k}=ak-a\kappa\log k+C_{\rm in}+O((\log k)/k),\qquad
 t_k=\frac ck+\frac{c\kappa\log k-c^2 C_{\rm in}}{k^2}
                      +O\!\left(\frac{\log^2 k}{k^3}\right).
\end{equation}
For each of the four quantities in the theorem, substitute $\mathbf p_2(t)$ for $\zv$ and expand at $t=0$. By Lemma~\ref{lem:jets} this gives $F_k=F_*+F_1t_k+F_2t_k^2+O(t_k^3)$ with $F_1,F_2$ independent of the start. Thus $\Delta F=cF_1$ and $C_F=c^2(F_2-C_{\rm in} F_1)$. Equations \eqref{eq:second} and \eqref{eq:theta} give \eqref{eq:constants}.

For explicit matrix formulas put $\mathbf P_*=\AAc\LL_*$, and let $\LL_t$ denote the derivative in $t$ at $(\tv_*,0)$ with the centered weights fixed. With $\mathbf{G}'_{X,*}[\hv]$ denoting the directional derivative, define
\[
 \Delta \mathbf{G}=\begin{pmatrix}
 \mathbf{G}'_{X,*}[\hv]+c\mathbf{B}_*&c\mathbf{Z}_*\tr\\ c\mathbf{Z}_*&c\mathbf{C}_*
 \end{pmatrix}.
\]
Differentiating \eqref{eq:det} and \eqref{eq:tri} gives
\begin{equation}\label{eq:delta}
 \boxed{\displaystyle
 \Delta\sig=\frac{\Delta \mathbf{G}-\sig_*\trace \Delta \mathbf{G}}{\trace \mathbf{G}_{X,*}},\qquad
 \first=c\LL_t+\LL_*\diag(\hv)(\II-\mathbf P_*).}
\end{equation}
For the second identity the log-weight derivative follows by differentiating $\mathbf{G}\LL=\AAc\tr \mathbf{D}$ for $t>0$ and passing to zero using \eqref{eq:tri}. The lower diagonal block of $\Delta\sig$ is $c\mathbf{C}_*/\trace \mathbf{G}_{X,*}\succ0$. Finally $\diag(\AAc\first)=\Delta\rv\ne0$. Thus each leading coefficient is nonzero.
\end{proof}

This settles the rate question at equality posed by Lerman and Zhang \cite{lz}, not merely by proving a bound but by determining the leading scatter matrix and its next correction. The companion result \cite[Theorem~5.1]{fits} already gives the $1/k$ order for the fit and leverages; \eqref{eq:main} specifies their coefficients and shows that the same $\kappa$ governs all four quantities.

To compute $\LL_t$, solve
\[
 \begin{pmatrix} \mathbf{G}_{X,*}&0\\ \mathbf{Z}_*&\mathbf{C}_*\end{pmatrix}\LL_t
 =\begin{pmatrix}0&\mathbf{Y}\tr\bm{\Omega}_{O,*}\\0&0\end{pmatrix}(\II-\mathbf P_*).
\]
Then $\gv=\Pi_U\diag(\AAc\LL_t)$ and $\mathbf{H}$ follows from \eqref{eq:cov}. Only two strict balancing problems and linear solves are needed. With $u=at$, the scalar map is $u^+=u-u^2+(1+\kappa)u^3+O(u^4)$; its iterative residue $-\kappa$ is invariant under smooth scalar coordinate changes with nonzero derivative \cite{cheritat}. This explains the common logarithmic coefficient.

\subsection{Consequences for the marginals, entropy and subspace}
The first-order signs in \eqref{eq:constants} identify $I,O$ eventually without knowledge of $V$, so
\begin{equation}\label{eq:marginal}
 \|\rv_k-\alpha\one\|_1=2\tau_k=\frac{2}{sk}+\frac{2\kappa\log k}{sk^2}+O(k^{-2}).
\end{equation}
For $\ell_J=d-|J\cap I|$, the probabilities \eqref{eq:basisprob} take the form
\begin{equation}\label{eq:faceprob}
 \pi_J(\tv,t)=\frac{(\det\AAc_J)^2\exp(\sum_{i\in J}\theta_i)t^{\ell_J}}
                         {\det \mathbf{G}_X\det \mathbf{C}\det(\II+t\mathbf{S})}.
\end{equation}
Thus they are smooth at zero and $\tau=\mathbb E_\pi\ell_J$. For the limiting distribution $\bm\pi_*$, supported on the face, the centered log weights cancel in the mean log ratio because the limiting marginals are $\alpha\one$. Consequently
\[
 \mathsf{KL}(\bm\pi_*\mid\bm\pi_k)=\mathcal D(\tv_k,t_k)-\mathcal D_0(\tv_*)
 =\tau_k+\frac{b}{2\rho^2}\tau_k^2+O(\tau_k^3).
\]
Indeed, expanding \eqref{eq:potential} on \eqref{eq:theta} gives $\rho t-bt^2/2+O(t^3)$; subtract \eqref{eq:second}. Here $b/(2\rho^2)=1/(2d)+s\kappa/2$. Off-face mass is $\tau_k+O(\tau_k^2)$.

If $\psi_k$ is the largest principal angle of the leading $d$-dimensional eigenspace and $V$, its graph $\mathbf{T}$ satisfies
\[
 \mathbf{T}(\mathbf{G}_X+t\mathbf{B}+t\mathbf{Z}\tr \mathbf{T})-t\mathbf{C}\mathbf{T}=t\mathbf{Z} .
\]
The implicit function theorem at $\mathbf{T}=t=0,\tv=\tv_*$ gives, along the orbit using \eqref{eq:theta}, $\mathbf{T}=t\mathbf{Z}\mathbf{G}_{X,*}^{-1}+O(t^2\|\mathbf{Z}\|)$. Hence $k\sin\psi_k\to c\|\mathbf{Z}_*\mathbf{G}_{X,*}^{-1}\|_2$; if $\mathbf{Z}_*=0$, then $k^2\sin\psi_k\to c\|\mathbf{Z}'_*[\hv]\mathbf{G}_{X,*}^{-1}\|_2$. When the first nonzero coefficient is $A_r$ at order $k^{-r}$ ($r=1$ or $2$), smoothness and \eqref{eq:phase} give $\sin\psi_k=A_r k^{-r}(1+r\kappa\log k/k+O(k^{-1}))$. Thus recovery of the range can be faster than scatter convergence.

\section{Uniform transition away from criticality}\label{sec:near}
The exact equality in \eqref{eq:critical} is fragile. Nevertheless, a small perturbation leaves a long interval of critical behavior before geometric convergence takes over.
\subsection{Transverse perturbations}\label{sec:law}
In the coordinates of \eqref{eq:blocks} consider a path
\begin{equation}\label{eq:design}
 \AAc(\sigma)=
 \begin{pmatrix}\mathbf{X}+\sigma \mathbf{X}_1&\sigma \mathbf{D}_\perp\\\mathbf{Y}+\sigma \mathbf{Y}_1&\mathbf{W}+\sigma \mathbf{W}_1\end{pmatrix},
 \qquad \sigma\ge0 .
\end{equation}
Assume \eqref{eq:critical} at zero. We keep the original index sets $I,O$ when forming $t_k$ and $\tau_k$ for $\sigma>0$. The latter is a signed difference once the inside rows have moved. In terms of the two unperturbed balanced blocks put
\begin{equation}\label{eq:coeff}
 \rho=\trace(\mathbf{G}_{X,*}^{-1}\mathbf{Y}\tr \mathbf{R}_{W,*}\mathbf{Y}),\qquad
 \beta=\trace(\mathbf{C}_*^{-1}\mathbf{D}_\perp\tr \mathbf{R}_{X,*}\mathbf{D}_\perp).
\end{equation}
The first number is exactly the positive scalar in \eqref{eq:first}. We call the perturbation \emph{transverse} when $\beta>0$. This means at least one column of $\mathbf{D}_\perp$ lies outside $\operatorname{col}\mathbf{X}$. For example, if all the inside rows rotate together to first order, $\mathbf{D}_\perp=\mathbf{X}\mathbf{H}_1$ and $\beta=0$. Such a change can preserve criticality. A generic perturbation of the inside rows has $\beta>0$ (indeed $n_O>e$ by $\rank[\,\mathbf{Y}\ \mathbf{W}\,]>e$, whence $\alpha<1$ and $n_I>d$).

For the transverse case define
\begin{equation}\label{eq:phi}
 q_k=\frac{\sigma}{t_k},\qquad
 q_\infty=\sqrt{\rho/\beta},\qquad \gamma=s\sqrt{\rho\beta},\qquad
 \phi(x)=q_\infty\tanh(\gamma x).
\end{equation}
The geometric-mean convention for the weights fixes the units of $q$. A constant change in the relative units of the two balanced blocks rescales $\rho$ and $\beta$ inversely, leaving $\gamma$ unchanged.

\begin{theorem}[Transition at the threshold]\label{th:trans}
Assume $\beta>0$ and positive initial weights continuous at $\sigma=0$. For all sufficiently small $\sigma>0$ the design is strict. With $\kappa$ given by \eqref{eq:kappa} for the unperturbed design, as $\sigma\downarrow0$ the expansion
\begin{equation}\label{eq:trans}
 \boxed{\displaystyle q_k=\phi(k\sigma)-
    \kappa\sigma\phi'(k\sigma)\log\!\big(\min\{k,\sigma^{-1}\}\big)+O(\sigma)}
\end{equation}
holds uniformly over all integers $k\ge1$, with a remainder constant that may depend on the initial weight family. In particular, if $k\sigma\to x$ with $0<x<\infty$,
\begin{equation}\label{eq:dlimit}
 \frac{\tau_k}{\sigma}\longrightarrow
 \frac{\rho}{\phi(x)}-\beta\phi(x)=2\sqrt{\rho\beta}\,\csch(2\gamma x).
\end{equation}
At the perturbed fixed point the eigenvalue of the weight update, modulo common scale, that tends to one is $1-2\gamma\sigma+O(\sigma^2)$. All remaining eigenvalues stay bounded in modulus below one by a fixed margin.
\end{theorem}

The leading scale equation is the saddle-node normal form
\[
 t^+=t-s\rho t^2+s\beta\sigma^2+O(t^3)
\]
in the region of bounded $q=\sigma/t$ and $\|\zv\|=O(t)$. Its unfolding parameter is $\sigma^2$ (only the positive branch is physical). The square-root scale, the hyperbolic tangent profile for the reciprocal scale, and the eigenvalue tending to one are three consequences of this normal form. This makes precise the critical-slowing-down analogy discussed by Lerman and Zhang \cite{lz}; we do not require a smooth extension in independent $(t,\sigma)$ across $t=0$.

For $k\to\infty$ with $k\sigma\to0$ we recover $\tau_k\sim1/(sk)$. For $k$ comparable to $1/\sigma$, \eqref{eq:dlimit} describes the transition. For fixed small $\sigma>0$ convergence is eventually geometric. The eigenvalue describes the slowest local mode. A particular observable or initial condition can suppress that mode.

\subsection{Proof of Theorem~\ref{th:trans}}\label{sec:proof}
\topic{1. The extra term in the deficit.}
Substitute $\sigma=tq$ and initially take $0\le q\le q_{\max}$ with $q_{\max}$ fixed. Write $\mathbf{X}_\sigma=\mathbf{X}+\sigma \mathbf{X}_1$ and use similar subscripts for $\mathbf{Y},\mathbf{W}$ and the four Gram blocks calculated from them at $\tv=\tv_*+\zv$. Divide the bottom $e$ rows of $\mathbf{G}$ by $t$. The determinant of the resulting matrix
\[
 \begin{pmatrix}
 \mathbf{G}_{X,\sigma}+t\mathbf{B}_\sigma &t(\mathbf{Z}_\sigma\tr+q \mathbf{X}_\sigma\tr\bm{\Omega}_I \mathbf{D}_\perp)\\
 \mathbf{Z}_\sigma+q\mathbf{D}_\perp\tr\bm{\Omega}_I \mathbf{X}_\sigma&\mathbf{C}_\sigma+tq^2\mathbf{D}_\perp\tr\bm{\Omega}_I \mathbf{D}_\perp
 \end{pmatrix}
\]
is $\det \mathbf{G}/t^e$. At $t=0$ it is $\det \mathbf{G}_X\det \mathbf{C}>0$. Thus its logarithm, the potential $\mathcal D$ of the perturbed problem, is smooth in $(\tv,t,q)$ near $(\tv_*,0,q)$.

Set $\mathbf{E}=\mathbf{D}_\perp\tr\bm{\Omega}_I \mathbf{X}$. Taking a Schur complement of the upper block shows that the coefficient of $t$ in this logarithm is
\[
 q\,\partial_\sigma\log(\det \mathbf{G}_{X,\sigma}\det \mathbf{C}_\sigma)\big|_{\sigma=0}
 +\trace(\mathbf{G}_X^{-1}\mathbf{B})+\trace\!\left[
 \mathbf{C}^{-1}\{q^2\mathbf{D}_\perp\tr\bm{\Omega}_I \mathbf{D}_\perp-(\mathbf{Z}+q\mathbf{E})\mathbf{G}_X^{-1}(\mathbf{Z}+q\mathbf{E})\tr\}\right].
\]
The constant and quadratic terms in $q$ are $\rho(\tv)$ and $\beta(\tv)$ from \eqref{eq:coeff}, evaluated at the current centered weights. Denote the coefficient of $q$ by $b_1(\tv)$. Thus
\[
 \mathcal D=\mathcal D_0+t\{\rho(\tv)+q b_1(\tv)+q^2\beta(\tv)\}+O(t^2).
\]
Varying the scale at \emph{fixed data} requires keeping $\sigma=tq$ fixed. The logarithmic derivative is therefore $t\partial_t-q\partial_q$. It cancels the entire mixed term and reverses the sign of the quadratic term. We obtain
\begin{equation}\label{eq:def}
 \tau=(t\partial_t-q\partial_q)\mathcal D
      =t(\rho-\beta q^2)+O(t\|\zv\|+t^2).
\end{equation}
The bound is uniform for bounded $q$ by Taylor expansion of a smooth function. As before $\Pi_U\rv=\nabla_U\mathcal D$ and the two group totals determine the remaining components. In particular $\rv$ is smooth and positive near $(\zv,t)=(0,0)$.

For $\sigma>0$, the inside rank equals $\rank[\,\mathbf{X}_\sigma\ \mathbf{D}_\perp\,]$, which is at least $d+1$ for small $\sigma$ by transversality. All strict inequalities in \eqref{eq:sets} persist by continuity of finitely many nonzero minors. This proves strictness.
\topic{2. Controlling changes within each group.}
Put $\ell(\zv,t,q)=\overline{\log \mathbf{r}}_I-\overline{\log \mathbf{r}}_O$, where bars denote group averages. The exact update is
\[
 \zv^+=\zv-\Pi_U\log\rv,\qquad t^+=te^\ell,\qquad q^+=qe^{-\ell}.
\]

At $t=0$ the two blocks have their separate leverages independently of $q$, by the potential expansion. Thus $f_{\zv}(0,0,q)=\mathbf{B}_0$ as in \eqref{eq:H}, where $f$ is the centered update. The group sums are constant at $t=0$, so $\ell_{\zv}(0,0,q)=0$. Uniform Taylor expansion gives
\[
 \|\zv^+\|\le\eta\|\zv\|+C_{\rm loc}t,\qquad
 \ell=-s\tau+O((\|\zv\|+t)^2),\qquad \eta<1 .
\]
In a region $\|\zv\|\le Lt$ with $L$ sufficiently large these imply
\begin{equation}\label{eq:euler}
 q^+=q+\sigma F(q)+O(\sigma t),\qquad F(q)=s(\rho-\beta q^2).
\end{equation}
The key point is that $qt=\sigma$ holds exactly.

Here are details ensuring that the estimates hold for all subsequent steps. Put $q_\infty=\sqrt{\rho/\beta}$, take $q_{\max}=2q_\infty$ and fix $0<\delta<q_\infty/2$. On the unperturbed orbit choose a large fixed $j_0$ with $t_{j_0}$ small. Equation~\eqref{eq:theta} gives bounded $\|\zv_{j_0}\|/t_{j_0}$ as $j_0$ increases. Choose $L$ strictly larger than that bound and large enough that $\eta L+C_{\rm loc}<L$, and then choose $j_0$ sufficiently large. By finite-step continuity the perturbed orbit enters this region at $j_0$ with $q_{j_0}=O(\sigma)$. Since $t^+/t=1+O(t)$, the bound $\|\zv\|\le Lt$ propagates. Up to $q=\delta$ the increments of $q$ are between two positive multiples of $\sigma$, so $t$ decreases. Subsequently $[\delta,q_{\max}]$ is invariant for small $\sigma$ by the strict inward signs of $F$ near both endpoints and bounded increments. There $t\le\sigma/\delta$. These estimates close the induction and show that the first index $k_0$ with $q_{k_0}\ge\delta$ is of order $\sigma^{-1}$.

\topic{3. The logarithmic displacement.}
Let $f(\zv,t,q)=\zv-\Pi_U\log\rv$ and put $\pv(q)=(\II-\mathbf{B}_0)^{-1} f_t(0,0,q)$. Then
\[
 \zv_k=t_k \pv(q_k)+O(t_k^2).
\]
Indeed the defect of this approximation after one step is $O(t_k^2)$ since $q^+-q=O(\sigma)=O(t)$ and $t^+-t=O(t^2)$. The error contracts with a factor below one, even after division by $(t^+)^2$, since $t^+/t=1+O(t)$. Its initial scaled value is bounded at the fixed index $j_0$. Because $\ell_{\zv}=O(t)$ in the region, replacing $\zv$ by $t\pv(q)$ changes $\ell$ by $O(t^3)$. Consequently
\begin{equation}\label{eq:fine}
 q^+=q+\sigma\{F(q)+tj_1(q)+O(t^2)\},\qquad j_1(0)=-a^2\kappa ,
\end{equation}
where $j_1$ is smooth. The bracket is $(e^{-\ell}-1)/t$, so its coefficient at $q=0$ follows directly from \eqref{eq:clock}.

For $j_0\le k\le k_0$, $t_k\asymp1/k$ and $q_k=O(\sigma k)$ by the preceding increment bounds. Summing $(1/t)^+ -1/t=a+O(q^2+t)$ gives
\[
  1/t_k=ak+O(1+\log k+\sigma^2 k^3),\qquad
  \sum_{j=j_0}^{k-1}t_j=a^{-1}\log k+O(1).
\]
The second bound follows by summing the differences from $1/(aj)$, which are $O((1+\log j)/j^2+\sigma^2 j)$.

On this initial interval let $\mathcal H(q)=\int_0^q du/F(u)$, so $\mathcal H^{-1}=\phi$. Since $j_1(q)/F(q)=-a\kappa+O(q)$, Taylor expansion of $\mathcal H$ gives
\[
 \mathcal H(q^+)-\mathcal H(q)=\sigma-a\kappa\sigma t+O(\sigma t^2+\sigma^2).
\]
Summation yields $\mathcal H(q_k)=k\sigma-\kappa\sigma\log k+O(\sigma)$. Inverting and expanding proves \eqref{eq:trans} up to $k_0$, since $\sigma^2\log^2(1/\sigma)=o(\sigma)$ and $\log k_0=\log(1/\sigma)+O(1)$.

For $k\ge k_0$ compare $q_k$ with $\phi(k\sigma-\kappa\sigma\log(1/\sigma))$. Both satisfy the Euler step for $F$ with one-step error $O(\sigma^2)$ and start within $O(\sigma)$ of each other. On $[\delta/2,q_{\max}]$ the Euler map contracts by a factor at most $1-c_0\sigma$ with $c_0>0$. Summing the errors costs $O(\sigma)$ uniformly in the number of remaining steps. This proves \eqref{eq:trans}, including the first finitely many steps by increasing the constant. Equation~\eqref{eq:def} gives \eqref{eq:dlimit}.

\topic{4. The slow eigenvalue.}
For fixed small positive $\sigma$ strictness gives convergence to the balanced weights. At the limit $t=\sigma/q$ and \eqref{eq:euler} gives $q=q_\infty+O(\sigma)$, $\zv=O(\sigma)$. In $(\zv,q)$ coordinates the diagonal blocks of the Jacobian are $\mathbf{B}_0+O(\sigma)$ and $1+\sigma F'(q_\infty)+O(\sigma^2)$. The off-diagonal blocks are $O(\sigma)$ because the centered map at $t=0$ is independent of $q$ and $\ell_{\zv}=O(\sigma)$ at this fixed point. For the scalar block, differentiate at fixed $\zv$ using $t=\sigma/q$. The remainder in $\ell=-s t(\rho-\beta q^2)+O((\|\zv\|+t)^2)$ is smooth and vanishes to second order in $(\zv,t)$ for every $q$. Its total $q$ derivative with $\zv$ fixed is therefore $O(\sigma^2)$ near the fixed point, since $dt/dq=O(\sigma)$. A Schur complement at the isolated eigenvalue near one changes its scalar block by $O(\sigma^2)$. Finally $F'(q_\infty)=-2\gamma$. \hfill$\square$

The critical-slowing-down analogy in \cite{lz} and the positive-gap scaling-flow results in \cite{klr} give context for this bifurcation. The new information is the discrete, uniform transition formula \eqref{eq:trans}: beyond the leading saddle-node profile, the critical coefficient $\kappa$ specifies the accumulated logarithmic phase error, and the late-time contraction makes its remainder uniform even as $k\sigma\to\infty$.

\subsection{An exact example and numerical check}\label{sec:plane}
For the four observations
\[
   (1,\sigma),\ (1,-\sigma),\ (1,1),\ (1,-1),\qquad \sig_0=\II,
\]
the first two weights agree, as do the last two. Their ratio $\mathcal R_k$ (inside over outside) satisfies
\[
 \mathcal R_1=\frac{2}{1+\sigma^2},\qquad
 \mathcal R_{k+1}=\frac{(1+\sigma^2)\mathcal R_k+2}{2\sigma^2\mathcal R_k+1+\sigma^2}.
\]
The hyperbolic-tangent addition formula gives the exact solution
\begin{equation}\label{eq:plane}
 \mathcal R_k=\frac{\tanh(2k\,\artanh\sigma)}{\sigma},\qquad
 \mathcal R_k(0)=2k.
\end{equation}
At $\sigma=0$, $\sig_k=\diag(2k+1,1)/(2k+2)$ and $\tau_k=1/(2k+1)$; $\kappa=0$. For fixed $\sigma>0$ the ratio tends to $1/\sigma$ with contraction factor $((1-\sigma)/(1+\sigma))^2$. This example exhibits the entire transition exactly.

A nonzero logarithmic coefficient occurs for the following six-row design (system A):
\begin{equation}\label{eq:tiltA}
 (1,\sigma,0),\ (1,-\sigma,0),\ (0,1,0),\ (0,0,1),\
 (1,1,1),\ (1,1,-1).
\end{equation}
At $\sigma=0$ the sole critical subspace is the first coordinate line: $d=1,e=2,s=3/2$. The last four rows project to distinct lines in $V^\perp$ and have rank three before projection. The balanced weights are $\bm{\Omega}_{I,*}=\II_2$ and $\bm{\Omega}_{O,*}=\sqrt2\,\diag(1,1,1/2,1/2)$, giving $\mathbf{G}_{X,*}=(2)$, $\mathbf{C}_*=2\sqrt2\,\II_2$, $\rho=\sqrt2/4$, $\beta=1/\sqrt2$, $\gamma=3/4$, $\kappa=1/3$. Thus $\phi(x)=\tanh(3x/4)/\sqrt2$.

One can measure $\kappa$ independently of the start-dependent constant using
\begin{equation}\label{eq:slope}
 \Xi_k=k(s k\tau_k-1),\qquad \widehat\kappa_k=(\Xi_{2k}-\Xi_k)/\log 2.
\end{equation}
By \eqref{eq:phase} and $\tau_k=\rho t_k-bt_k^2+O(t_k^3)$,
\[
 \Xi_k=\kappa\log k-C_{\rm in}/a-sbc^2+O((\log k)^2/k),\qquad
 \widehat\kappa_k=\kappa+O((\log k)^2/k).
\]

For system A at $\sigma=0$ the estimates at $k=256,1024,4096,16384$ are $0.325389$, $0.332576$, $0.333380$, $0.333385$. With $\sigma=1/N_\sigma$, $k=N_\sigma$, the transition correction predicts $U_N=-\kappa\log N+O(1)$ for $U_N=N(q_N-\phi(1))/\phi'(1)$. Table~\ref{tab:phase} compares the unscaled profile, deficit and displacement. The observed difference diagnostic approaches $\kappa$; convergence of these differences is stronger than the bounded-remainder assertion of Theorem~\ref{th:trans}.
\begin{table}[htbp]
\centering\small
\caption{Transition in system A at $k=N_\sigma=1/\sigma$. Here $N=N_\sigma$ and $\chi_N=-(U_N-U_{N/2})/\log 2$.}\label{tab:phase}
\begin{tabular}{@{}rrrrr@{}}\toprule
$N$ & $q_N$ & $\tau_N/\sigma$ & $U_N$ & $\chi_N$\\\midrule
64 & .45394940 & .44605313 & .977287 & \textemdash\\
1024 & .44914246 & .46882272 & .078746 & .331778\\
8192 & .44909443 & .46960574 & $-.613766$ & .333246\\\midrule
Limit & .44911813 & .46964244 & & $1/3$\\\bottomrule
\end{tabular}
\end{table}
\section{Sinkhorn scaling with two connected blocks}\label{sec:sinkhorn}
\subsection{Embedding uniform-marginal scaling}\label{sec:lift}
The planar design is a small instance of a general construction. Uniform-marginal Sinkhorn scaling embeds in ordinary Tyler iteration; with arbitrary positive marginals the weighted reduction below uses the original row weights, rather than requiring a lift to unweighted Tyler iteration.

\begin{proposition}[Signed square-root embedding]\label{prop:lift}
Let $\mathbf{K}\ge0$ be an $N\times m$ matrix with no zero row or column. Let $\mathcal S=(\bm\epsilon^{(1)},\ldots,\bm\epsilon^{(\nu)})$ be a list of $\nu$ sign vectors in $\{-1,1\}^m$, with repetition allowed, such that the associated sign matrix has mutually orthogonal columns. For example, take all $2^m$ sign vectors, or use $m$ columns of a Hadamard matrix. Give row $i$ the $\nu$ observations
\[
 \av_{i,l}=(\epsilon^{(l)}_1\sqrt{K_{i1}},\ldots,
            \epsilon^{(l)}_m\sqrt{K_{im}})\tr,\qquad 1\le l\le\nu .
\]
Start with positive weights equal within each group of copies. At every iteration they remain equal there, and the iteration on their common weights $w_i$ is exactly Sinkhorn scaling of $\mathbf{K}$ to column sums one and row sums $m/N$, up to a common weight factor.
\end{proposition}
\begin{proof}
Orthogonality of the sign columns gives
\[
 G_{jj}=\nu\sum_i w_i K_{ij}>0,\qquad G_{j\ell}=0\quad(j\ne\ell).
\]
Thus the design spans $\RR^m$. Put $\alpha_S=m/N$ and
\[
 C_{ij}(\mathbf{w})=\frac{w_iK_{ij}}{\sum_\ell w_\ell K_{\ell j}},
 \qquad \varrho_i(\mathbf{w})=\sum_{j=1}^m C_{ij}(\mathbf{w}).
\]
The column sums of $\mathbf{C}(\mathbf{w})$ are one, and the leverage of any copy of row $i$ is $\varrho_i(\mathbf{w})/\nu$. The update $w_i^+=\nu w_i/\varrho_i(\mathbf{w})$ is independent of its signs. Row normalization multiplies row $i$ by $\alpha_S/\varrho_i(\mathbf{w})$ and the following column normalization gives $\mathbf{C}(\mathbf{w}^+)$. The common factor $\nu/\alpha_S$ has no effect on $\mathbf{C}$, so these are the same iteration. A diagonal positive definite scatter also induces group-equal starting weights.
\end{proof}

The operator-scaling formulation of Tyler's estimator in \cite{fm} motivates this connection. A signed lift can introduce additional tight rank constraints; the subsequent analysis acts on the original row weights, where those constraints need not be excluded. In particular, arbitrary real-valued marginals will not require replication of rows or columns.

In particular the four-row design in \eqref{eq:plane} is the signed lift of $\mathbf{K}_\sigma=\left(\begin{smallmatrix}1&\sigma^2\\1&1\end{smallmatrix}\right)$. Its deficit is $(1-\sigma^2\mathcal R_k^2)/[(1+\mathcal R_k)(1+\sigma^2\mathcal R_k)]$. At zero the marginal error is asymptotic to $1/k$, illustrating the known sharp order \cite{achilles,qu,wang}; see also Soules \cite[p.~19]{soules}. This is the nearly decomposable family of Aristodemo and Gemignani \cite[Example~2.5]{ag}, with opening parameter $\varepsilon=\sigma^2$; its elementary exact solution is a benchmark for the general transition law.
\subsection{Second-order marginal asymptotics}\label{sec:sinkcrit}
Suppose that, after row and column permutations,
\begin{equation}\label{eq:sinkblock}
 \mathbf{K}=\begin{pmatrix}\mathbf{K}_I&0\\\mathbf{K}_{OI}&\mathbf{K}_O\end{pmatrix},\qquad
 \mathbf{K}_{OI}\ne0.
\end{equation}
Let $\mu_i>0$ and $\nu_j>0$ denote the row and column targets with the same total mass $M$. Write $J_I,J_O$ for the two column groups. Assume
\[
 M_I=\sum_{i\in I}\mu_i=\sum_{j\in J_I}\nu_j,\qquad
 M_O=\sum_{i\in O}\mu_i=\sum_{j\in J_O}\nu_j,\qquad
 s=\frac1{M_I}+\frac1{M_O}.
\]
Each diagonal block is assumed to admit a finite positive diagonal scaling to its prescribed marginals, and its bipartite support graph is connected. We count one iteration as row normalization followed by column normalization, starting with a column-normalized matrix:
\begin{equation}\label{eq:generalSink}
 C_{ij}(\mathbf{w})=\frac{\nu_j w_iK_{ij}}{\sum_l w_l K_{lj}},\qquad
 \varrho_i(\mathbf{w})=\sum_j C_{ij}(\mathbf{w}),\qquad
 w_i^+=\frac{\mu_i}{\varrho_i(\mathbf{w})}w_i.
\end{equation}

Use the weighted inner product $\langle \xv,\mathbf y\rangle_\mu=\xv\tr \mathbf{D}_\mu\mathbf y$, $\mathbf{D}_\mu=\diag(\mu_i)$, and let $U$ denote the space of log weights with zero $\bm\mu$-weighted mean in each group. Its orthogonal projection $\Pi_\mu$ subtracts the two weighted means. Up to common scale write $\mathbf{w}_I=e^{\mathbf{u}_I}$, $\mathbf{w}_O=t e^{\mathbf{u}_O}$ with $\mathbf{u}\in U$. Denote the weighted column sums of $\mathbf{K}_I,\mathbf{K}_{OI},\mathbf{K}_O$ by $\ell_j(\mathbf{u}),v_j(\mathbf{u}),c_j(\mathbf{u})$, respectively. Put
\[
 R_j(\mathbf{u})=v_j(\mathbf{u})/\ell_j(\mathbf{u}),\qquad
 \rho(\mathbf{u})=\sum_{j\in J_I}\nu_j R_j(\mathbf{u}),\qquad
 b_0(\mathbf{u})=\sum_{j\in J_I}\nu_j R_j(\mathbf{u})^2.
\]
Let $\mathbf{u}_*$ be the separately centered balance of the diagonal blocks, $\rho=\rho(\mathbf{u}_*)$, and $\mathbf{g}=\nabla_{\mu,U}\rho(\mathbf{u}_*)$, where the gradient uses the weighted inner product. For a balanced diagonal block $\mathbf{C}_T$ ($T=I,O$), define the Hessian operator $\mathbf{H}$ blockwise on $U$ by
\begin{equation}\label{eq:sinkH}
 \mathbf{H}_T=\II-\mathbf{D}_{\mu_T}^{-1}\mathbf{C}_T \mathbf{D}_{\nu_T}^{-1}\mathbf{C}_T\tr .
\end{equation}
Here $\mathbf{D}_{\nu_T}$ is the diagonal matrix of the corresponding column targets. The ordinary (unweighted) partial derivatives of $\rho$ at balance are $-\mathbf{C}_I(R_j)_j$ on $I$ and $e^{u_i}\sum_{j\in J_I}\nu_j(\mathbf{K}_{OI})_{ij}/\ell_j$ on $O$; multiply by $\mathbf{D}_\mu^{-1}$ and project with $\Pi_\mu$ to obtain $\mathbf{g}$. Thus
\begin{equation}\label{eq:sinkkappa}
 b=b_0(\mathbf{u}_*)+\langle \mathbf{g},\mathbf{H}^{-1}\mathbf{g}\rangle_\mu,\qquad
 \boxed{\displaystyle\kappa=\frac1s\left(\frac b{\rho^2}-\frac1{M_I}\right).}
\end{equation}
As in \eqref{eq:kappa}, $\kappa\ge0$ by the weighted Cauchy--Schwarz inequality. The quadratic term is the same if computed using an ordinary Hessian and covector gradient on any basis of $U$.

\begin{corollary}[Second-order Sinkhorn marginal asymptotics]\label{cor:sink}
Under these block assumptions, for every positive start,
\begin{equation}\label{eq:sinkerr}
 \boxed{\displaystyle
 \sum_i |\varrho_i(\mathbf{w}_k)-\mu_i|
 =\frac{2}{sk}+\frac{2\kappa\log k}{sk^2}+O(k^{-2}),}
\end{equation}
where $s=1/M_I+1/M_O$ and $\kappa$ is given by \eqref{eq:sinkkappa}. For all sufficiently large $k$ the left side equals $2\tau_k$, where $\tau_k=M_I-\sum_{i\in I}\varrho_i(\mathbf{w}_k)$ is the fading lower-left mass. The remainder constant may depend on the start. In particular the leading coefficient is $2M_I M_O/M$, with no assumption of uniform or rational marginals.
\end{corollary}
\begin{proof}
The column-normalized potential is $\sum_j\nu_j\log(\sum_i w_iK_{ij})-\sum_i\mu_i\log w_i$. Equality of the block masses cancels the term $M_O\log t$, so on $U$ it is
\begin{align}
 \mathcal D_S(\mathbf{u},t)&=\mathcal D_{S,0}(\mathbf{u})+\sum_{j\in J_I}\nu_j\log(1+tR_j),\label{eq:sinkpot}\\
 \mathcal D_{S,0}(\mathbf{u})&=\sum_{j\in J_I}\nu_j\log\ell_j+\sum_{j\in J_O}\nu_j\log c_j.\nonumber
\end{align}
Its weighted gradient is $\nabla_{\mu,U}\mathcal D_S=\Pi_\mu(\mathbf{D}_\mu^{-1}\bm\varrho)$; its scale derivative is $\tau=t\partial_t\mathcal D_S>0$.

For a balanced block, the change in its potential for a log-weight change $\mathbf{z}$ is
\[
 \sum_{j\in J_T}\nu_j\left[\log\sum_{i\in T}P_{ij}e^{z_i}
                     -\sum_{i\in T}P_{ij}z_i\right],\qquad
 P_{ij}=(\mathbf{C}_T)_{ij}/\nu_j .
\]
Replacing the logarithm by the maximum on the column support gives a lower bound up to a constant. The resulting homogeneous function is nonnegative and vanishes only for groupwise constants by connectivity. Hence the block potential is coercive on the centered space. Differentiation yields \eqref{eq:sinkH} as a weighted self-adjoint operator: its quadratic form is a sum of columnwise variances weighted by $\nu_j$, so $0\prec \mathbf{H}\preceq\II$ on $U$.

For the update \eqref{eq:generalSink}, the weighted sum of the ratios of new to old column sums is $M$ (sum by rows, using $\varrho_i$). Weighted Jensen inequalities therefore give
\[
 \mathcal D_S^+-\mathcal D_S\le\sum_i\mu_i\log(\varrho_i/\mu_i)\le0.
\]
Since the potential is bounded below, $\varrho_i\to\mu_i$. Coercivity bounds $\mathbf{u}$, the nonzero lower-left block keeps $t$ bounded above, and $\tau\to0$ implies $t\to0$. The sole accumulation point of $\mathbf{u}$ is the separate balance $\mathbf{u}_*$.

Set $\mathbf{z}=\mathbf{u}-\mathbf{u}_*$ and $r_i^{\rm rel}=\varrho_i/\mu_i$. The exact centered and scale updates are
\begin{equation}\label{eq:sinkupdate}
 \mathbf{z}^+=\mathbf{z}-\Pi_\mu\log \mathbf r^{\rm rel},\qquad
 t^+=te^\ell,\qquad
 \ell=\overline{\log \mathbf r^{\rm rel}}_I^\mu-\overline{\log \mathbf r^{\rm rel}}_O^\mu .
\end{equation}
Here the bars are weighted means. The centered derivative is $\II-\mathbf{H}$, a strict contraction in $\|\cdot\|_\mu$. The proof of Lemma~\ref{lem:jets} works in this norm and gives $\mathbf{z}=-t\mathbf{H}^{-1}\mathbf{g}+O(t^2)$ and $\Pi_\mu \mathbf r^{\rm rel}=O(t^2)$. Expanding the deficit using this centered solution yields
\[
 \tau=t\sum_{j\in J_I}\frac{\nu_j R_j}{1+tR_j}=\rho t-bt^2+O(t^3).
\]
The weighted means of the ratios $\mathbf r^{\rm rel}$ are $1-\tau/M_I$ and $1+\tau/M_O$, and their within-group deviations are $O(t^2)$. The error between the weighted mean of their logarithms and the logarithm of the weighted mean is $O(t^4)$. Thus
\[
 \ell=-s\tau-\tfrac12(M_I^{-2}-M_O^{-2})\tau^2+O(t^3),\quad
 \frac1{t^+}-\frac1t=a-a^2\kappa t+O(t^2),\qquad a=s\rho .
\]
This is exactly \eqref{eq:clock} with \eqref{eq:sinkkappa}. Summation as in \eqref{eq:phase} gives $\tau_k=1/(sk)+\kappa\log k/(sk^2)+O(k^{-2})$. In each row the residual is $-\mu_i\tau/M_I+O(t^2)$ on $I$ and $+\mu_i\tau/M_O+O(t^2)$ on $O$; the eventual signs prove \eqref{eq:sinkerr}.
\end{proof}

Qu et al.\ \cite[Proposition~3 and Appendix~F.5 of the arXiv version]{qu} derive an inverse-linear lower bound for a fading entry; Wang \cite{wang} proves the sharp order of the marginal-error bound for general asymptotically scalable problems. For two connected blocks, \eqref{eq:sinkerr} gives the precise coefficient $2M_I M_O/M$, independent of the entries and start, and the logarithmic correction; neither is specified by the order estimate. He's density threshold \cite{hedensity} concerns complexity over classes of inputs, not these individual asymptotic coefficients.

\begin{example}[Two four-by-four scaling problems]\label{ex:sink4}
Consider the matrices
\[
 \mathbf{K}^{(1)}=\begin{pmatrix}2&1&0&0\\1&2&0&0\\1&2&3&1\\2&2&1&3\end{pmatrix},
 \qquad
 \mathbf{K}^{(2)}=\begin{pmatrix}1&1&0&0\\1&1&0&0\\1&0&1&1\\1&1&1&1\end{pmatrix}.
\]
With all row and column targets one, both have $M_I=M_O=2$, $s=1$ and unit centered balanced weights. Their diagonal blocks are positive and have equal row and column sums. For $\mathbf{K}^{(1)}$, $\mathbf{S}_*=\diag(1,4/3)$ and $\rho=7/3$. The centered gradient is $(1/18,-1/18,-1/6,1/6)\tr$ and the Hessian blocks are
\[
 \mathbf{H}_I=\frac49\begin{pmatrix}1&-1\\[2pt]-1&1\end{pmatrix},\qquad
 \mathbf{H}_O=\frac38\begin{pmatrix}1&-1\\[2pt]-1&1\end{pmatrix}.
\]
Hence $\mathbf{g}\tr \mathbf{H}^{-1}\mathbf{g}=35/432$ on the centered space and $\kappa=59/2352$.

The full-sign lift of $\mathbf{K}^{(2)}$ fails \eqref{eq:critical}: the two lines spanned by $(1,\pm1,0,0)$ each contain sixteen of its sixty-four rows, at the threshold for a one-dimensional subspace. Nevertheless Corollary~\ref{cor:sink} applies directly. Here $\mathbf{S}_*=\diag(1,1/2)$, $\rho=3/2$, $\mathbf{g}=(0,0,-1/4,1/4)\tr$, and
\[
 \mathbf{H}_I=\mathbf{H}_O=\frac12\begin{pmatrix}1&-1\\[2pt]-1&1\end{pmatrix}.
\]
Thus $\mathbf{g}\tr \mathbf{H}^{-1}\mathbf{g}=1/8$, and
\[
 \kappa=\frac{(5/4+1/8)}{(3/2)^2}-\frac12=\frac19.
\]
Table~\ref{tab:sinkcrit} uses unit initial row weights and the deficit of the column-normalized Sinkhorn iterates in \eqref{eq:slope} (not a simulation of a lifted design).
\end{example}
\begin{table}[htbp]
\centering\small
\caption{Logarithmic coefficient estimated from Sinkhorn iteration.}\label{tab:sinkcrit}
\begin{tabular}{@{}rrr@{}}\toprule
$k$ & $\mathbf{K}^{(1)}$ & $\mathbf{K}^{(2)}$\\\midrule
4096 & .02507882 & .11107912\\
8192 & .02508119 & .11108696\\
16384 & .02508271 & .11109443\\
32768 & .02508366 & .11110021\\\midrule
Theory & $59/2352$ & $1/9$\\\bottomrule
\end{tabular}
\end{table}

\subsection{Opening the zero block}\label{sec:sinktrans}
Now replace the zero block in \eqref{eq:sinkblock} by $\sigma^2 \mathbf{K}'$ with $\mathbf{K}'\ge0$, $\mathbf{K}'\ne0$. For each $\mathbf{u}$, let $\zeta_j(\mathbf{u})=\sum_{i\in I}e^{u_i}K'_{ij}$ for $j\in J_O$. At the separate balance set
\[
 \beta=\sum_{j\in J_O}\nu_j\frac{\zeta_j(\mathbf{u}_*)}{c_j(\mathbf{u}_*)}>0 .
\]
This is the weighted counterpart of \eqref{eq:coeff}. The following result is stated directly on the original row-weight space.

\begin{corollary}[Sinkhorn transition and closing spectral gap]\label{cor:sinktrans}
With the two-block assumptions of Corollary~\ref{cor:sink}, for positive initial row weights continuous at $\sigma=0$, define $q_k=\sigma/t_k$, $q_\infty=\sqrt{\rho/\beta}$, $\gamma=s\sqrt{\rho\beta}$, and $\phi(x)=q_\infty\tanh(\gamma x)$. Then \eqref{eq:trans} holds uniformly in $k\ge1$, with $\kappa$ from Corollary~\ref{cor:sink}. The signed deficit satisfies
\[
 \lim_{\substack{\sigma\downarrow0\\ k\sigma\to x}}
 \frac{\tau_k}{\sigma}=2\sqrt{\rho\beta}\,\csch(2\gamma x),
 \qquad 0<x<\infty.
\]
In this regime the $\ell_1$ marginal error divided by $\sigma$ tends to twice this value. The opened matrix has a finite positive scaling, and on row log weights modulo common scale the spectral gap of a full Sinkhorn cycle is
\begin{equation}\label{eq:sinkgap}
 1-\lambda_2=2s\sigma\sqrt{\rho\beta}+O(\sigma^2),
\end{equation}
where $\lambda_2$ is the eigenvalue tending to one. The other eigenvalues stay bounded away from one.
\end{corollary}
\begin{proof}
The exact potential in variables $(\mathbf{u},t,q)$ with $\sigma=tq$ is
\[
 \mathcal D_S=\mathcal D_{S,0}
 +\sum_{j\in J_I}\nu_j\log(1+tR_j)
 +\sum_{j\in J_O}\nu_j\log(1+tq^2\zeta_j/c_j).
\]
Its derivative $t\partial_t-q\partial_q$ at fixed data gives the signed deficit, the lower-left mass minus the upper-right mass. In particular its first-order expansion is \eqref{eq:def}, and the centered derivatives at $t=0$ are independent of $q$. The potential is smooth for bounded $q$ near $\mathbf{u}_*,t=0$, with the stable derivative $\II-\mathbf{H}$ on $U$ and with $\kappa$ at $q=0$ as computed in Corollary~\ref{cor:sink}. In \eqref{eq:sinkupdate} the group sums give $\ell=-s\tau+O((\|\mathbf{z}\|_\mu+t)^2)$, and the centered map at $t=0$ is independent of $q$. These are all the local hypotheses used in steps 2 and 3 of the proof of Theorem~\ref{th:trans}, with the weighted norm in place of the Euclidean norm. Since the critical orbit converges to $(\mathbf{u}_*,0)$, the same entry, contraction and summation estimates prove \eqref{eq:trans} and the signed-deficit limit. The argument there also gives centered marginal deviations $O(t^2)$ (the first-order centered gradient vanishes on $t\pv(q)$), while $\tau/\sigma$ tends to a strictly positive number for each such $x$. Thus the individual errors have the two group signs on compact positive transition intervals.

For fixed $\sigma>0$ the two positive logarithmic terms in this potential, in $(\mathbf{u},t)$ coordinates, have arguments $1+tv_j/\ell_j$ and $1+\sigma^2\zeta_j/(tc_j)$. On a sublevel set, $\mathbf{u}$ is bounded by coercivity of $\mathcal D_{S,0}$ and $t$ is bounded above and away from zero because both off-diagonal blocks are nonzero. The descent argument of Corollary~\ref{cor:sink} therefore gives finite balancing weights, unique modulo common scale by strict convexity on the centered full row space (the opened bipartite graph is connected). At balance the row log-weight derivative is $\mathbf{D}_\mu^{-1}\mathbf{C}\mathbf{D}_\nu^{-1}\mathbf{C}\tr$, where $\mathbf{C}$ is the full balanced matrix. Step 4 of the proof of Theorem~\ref{th:trans} applies to the centered and slow directions on the original row space and gives \eqref{eq:sinkgap}. It is similar to the symmetric matrix $\mathbf{D}_\mu^{-1/2}\mathbf{C}\mathbf{D}_\nu^{-1}\mathbf{C}\tr \mathbf{D}_\mu^{-1/2}$; thus the rate is the squared second singular value of $\mathbf{D}_\mu^{-1/2}\mathbf{C}\mathbf{D}_\nu^{-1/2}$.
\end{proof}

The endpoint rate itself is related to the classical result of Knight \cite{knight}. In the square two-by-two example of \cite[Example~2.5]{ag}, the balanced matrix is $(1+\sqrt\varepsilon)^{-1}\left(\begin{smallmatrix}1&\sqrt\varepsilon\\\sqrt\varepsilon&1\end{smallmatrix}\right)$, so its gap is exactly $4\sqrt\varepsilon/(1+\sqrt\varepsilon)^2$. The square-root behavior there is thus already implicit in the local spectral theory; our result supplies the general two-block coefficient and, more substantially, the full transition with its logarithmic time displacement. The global bound of He \cite[Theorem~1.1]{hegap} uses the positive gap of a finite scaling as input, so it does not cover the critical endpoint. For fixed square blocks with a unit-weight start, $t_\infty\asymp\sqrt\varepsilon$ and bounded centered weights give $D=O(\log(1/\varepsilon))$; substituting the gap into that bound at marginal tolerance $\delta\asymp\sqrt\varepsilon$ gives $O(\varepsilon^{-1/2}\log(1/\varepsilon))$ iterations, whereas the marginal profile here resolves the $\varepsilon^{-1/2}$ scale itself.

The time scale also differs from Wang's low-entropy dynamics \cite[Theorems~4.1--4.2]{wangdyn}: if the opening is a Gibbs factor $\varepsilon=e^{-\Delta/\eta}$ with entropy parameter $\eta$ and $\Delta>0$, our transition occurs at $k\asymp e^{\Delta/(2\eta)}$. This is a later scale than the $k\asymp\eta^{-1}$ dual dynamics in that work (even its extended approximation on $k=O(\eta^{-2})$ does not reach this scale).

For $\mathbf{K}^{(1)}$ in Example~\ref{ex:sink4}, take
\[
 \mathbf{K}'=\begin{pmatrix}1&2\\1/2&1\end{pmatrix}.
\]
Then $\rho=7/3$, $\beta=9/8$, $s=1$, so $\gamma=\sqrt{21/8}$. The limiting values at $k\sigma=1/2$ are $2\gamma\csch\gamma$ and $2\gamma$ for the signed deficit and gap divided by $\sigma$, respectively. Table~\ref{tab:sinktrans} compares these values with the direct Sinkhorn iteration from unit weights and the gap from the balanced matrix. If the new entries are of order $\varepsilon=\sigma^2$, this is a transition at $k=O(\varepsilon^{-1/2})$ with gap of order $\sqrt\varepsilon$. The logarithmic time displacement is inherited from the critical coefficient for arbitrary positive marginals.
\begin{table}[htbp]
\centering\small
\caption{Opening the zero block of $\mathbf{K}^{(1)}$. The deficit is evaluated at $k\sigma=1/2$.}\label{tab:sinktrans}
\begin{tabular}{@{}rrr@{}}\toprule
$\sigma$ & $\tau_k/\sigma$ & $(1-\lambda_2)/\sigma$\\\midrule
$1/64$ & 1.346818 & 3.147307\\
$1/1024$ & 1.335621 & 3.234423\\
$1/4096$ & 1.334849 & 3.238882\\\midrule
Theory & 1.334539 & 3.240370\\\bottomrule
\end{tabular}
\end{table}

\paragraph{Nonuniform-marginal check.}
Take
\[
 \mathbf{K}_I=\begin{pmatrix}2&1\\1&4\end{pmatrix},\quad
 \mathbf{K}_O=\begin{pmatrix}1&2\\3&1\end{pmatrix},\quad
 \mathbf{K}_{OI}=\begin{pmatrix}1&2\\1/2&3\end{pmatrix},\quad
 \mathbf{K}'=\begin{pmatrix}1&2\\1/2&1\end{pmatrix}.
\]
For targets $\bm\mu=(3,5,3,4)\tr$, $\bm\nu=(3,5,4,3)\tr$, the separate centered weights are zero, $M_I=8,M_O=7$, $\rho=6.5$, $\beta=4.5$, and \eqref{eq:sinkkappa} gives $\kappa=0.05581596$. From unit initial weights, at $k=65536$ the measured $k\|\bm\varrho-\bm\mu\|_1=7.466729$ (limit $112/15$), and the doubling estimate \eqref{eq:slope} gives $0.05581387$. At $\sigma=1/4096$, $k\sigma=1/2$, the signed deficit divided by $\sigma$ is $5.379745$, compared with the transition prediction $5.378053$. These checks use the actual nonuniform-target iteration \eqref{eq:generalSink}.
\section{Application to scale-invariant least squares}\label{sec:applications}
\subsection{An order-one jump in the limiting fit}\label{sec:jump}
Define the nonzero operator
\[
 \mathcal J\bv=\binom{0}{\mathbf{C}_*^{-1}\mathbf{D}_\perp\tr \mathbf{R}_{X,*}\bv_I}.
\]
\begin{corollary}[Jump in the fit]\label{cor:jump}
Under Theorem~\ref{th:trans}, as $\sigma\downarrow0$ with $k\sigma\to x\in(0,\infty)$,
\begin{equation}\label{eq:fit}
 \LL_k(\sigma)\longrightarrow\LL_*+\phi(x)\mathcal J,\qquad \sig_k(\sigma)\longrightarrow\sig_*.
\end{equation}
The lower scatter block divided by $\sigma$ tends to $\mathbf{C}_*/(\phi(x)\trace \mathbf{G}_{X,*})$. The same limits hold for the converged quantities at positive $\sigma$ followed by $\sigma\downarrow0$, with $\phi(x)$ replaced by $q_\infty$.
\end{corollary}
\begin{proof}
We have $\|\zv_k\|=O(t_k)$ and $t_k=\sigma/q_k$, $q_k\to\phi(x)>0$. Divide the last $e$ normal equations by $t_k$ as in \eqref{eq:tri}. The top equations give $\mathbf{u}_0$ in \eqref{eq:limits}; the bottom equations acquire the term $q_k \mathbf{D}_\perp\tr\bm{\Omega}_{I,*}(\mathbf{X}\mathbf{u}_0-\bv_I)$ in the limit. This gives the correction $\phi(x)\mathcal J$. The lower Gram block is $t_k \mathbf{C}_*+o(\sigma)$ and the top block tends to $\mathbf{G}_{X,*}\succ0$. At the perturbed fixed point $q=q_\infty+O(\sigma)$, so the same argument applies.
\end{proof}
Since $\beta>0$ implies $\mathbf{D}_\perp\tr \mathbf{R}_{X,*}\ne0$, the limits of the fitting operator do not commute:
\[
 \lim_{\sigma\downarrow0}\lim_{k\to\infty}\LL_k(\sigma)=\LL_*+q_\infty\mathcal J,\qquad
 \lim_{k\to\infty}\lim_{\sigma\downarrow0}\LL_k(\sigma)=\LL_* .
\]
Both orders give the same scatter. The scatter-limit result of Lerman and Zhang \cite{lz} and the fitting limit at exact criticality in \cite{fits} therefore do not control the perturbed fitting limit; \eqref{eq:fit} quantifies the noncommuting limits and the transient that connects them. For a particular response the jump vanishes exactly when $\mathbf{D}_\perp\tr \mathbf{R}_{X,*}\bv_I=0$, including consistent inside data. On compact positive transition intervals one can replace $\phi(x)$ in \eqref{eq:fit} by the corrected profile \eqref{eq:trans} with operator error $O(\sigma)$.

For the planar example \eqref{eq:plane}, data $\bv=(1,-1,0,0)\tr$ give the fit $(0,\sigma\mathcal R_k/(1+\sigma^2\mathcal R_k))\tr$. Its second component tends to $1$ if one iterates first and $0$ if one takes $\sigma\downarrow0$ first.

\subsection{Extrapolation in the leverage deficit}\label{sec:defex}
At criticality the measured deficit from \eqref{eq:marginal} provides an observable coordinate for all smooth outputs of the iteration. Unlike extrapolation in $1/k$, it removes the logarithm without estimating $\kappa$. In particular,
\begin{equation}\label{eq:linex}
 \mathcal E_k=\frac{\tau_k\LL_{2k}-\tau_{2k}\LL_k}{\tau_k-\tau_{2k}}
              =\LL_*+O(k^{-2}).
\end{equation}
\begin{theorem}[Expansion in the deficit]\label{th:defex}
Under \eqref{eq:critical}, let $F_k$ be any one of $\LL_k,\sig_k,\rv_k$ or $\bm\pi_k$. For each fixed positive integer $p$ there are coefficients $\mathcal C_j$, independent of the positive start, such that
\begin{equation}\label{eq:tauSeries}
 F_k=F_*+\sum_{j=1}^p \mathcal C_j\tau_k^j+O(\tau_k^{p+1}).
\end{equation}
Use the nodes $\tau_k,\tau_{2k},\ldots,\tau_{(p+1)k}$ for polynomial interpolation of degree at most $p$. The value at zero differs from $F_*$ by $O(k^{-p-1})$. The constants in the error bounds may depend on the start.
\end{theorem}
\begin{proof}
By Lemma~\ref{lem:jets}, replacing $\zv_k$ by $\mathbf p_p(t_k)$ in any of the indicated smooth functions costs $O(t_k^{p+1})$.
Along this polynomial curve the deficit is a smooth scalar function of $t$ with derivative $\rho>0$ at zero. Invert it locally and expand each composed function through degree $p$. Replacing the deficit on the curve by the observed one changes the answer by $O(t_k^{p+1})$. This proves \eqref{eq:tauSeries}. All the polynomial coefficients have been obtained from the update at the limit, independently of the start.

For $\tau_{jk}$ as nodes, the weights at zero are
\begin{equation}\label{eq:lagrange}
 \omega_{j,k}=\prod_{\substack{1\le i\le p+1\\i\ne j}}
                      \frac{\tau_{ik}}{\tau_{ik}-\tau_{jk}} .
\end{equation}
The scaled nodes $sk\tau_{jk}$ tend to the distinct numbers $1/j$. Thus all denominators are nonzero eventually and the weights remain bounded for fixed $p$. Polynomial exactness cancels the terms of degrees one through $p$ in \eqref{eq:tauSeries}, proving the error bound.
\end{proof}

The linear coefficient is $s\Delta F$ for $\LL,\sig,\rv$. For fixed degree these are finite expansions, not claims of convergence of an infinite series. Large or nearly coincident interpolation weights can amplify error; negative weights may destroy scatter positivity. When the critical rows are known, stable QR evaluation of $\tau$ is possible: with weighted blocks $\mathbf{X}_w,\mathbf{Y}_w,\mathbf{W}_w$, project $\mathbf{Y}_w$ orthogonally off $\operatorname{col}\mathbf{W}_w$ and orthonormalize the columns of the stacked block $[\mathbf{X}_w\tr,\ ((\II-\mathbf{Q}\mathbf{Q}\tr)\mathbf{Y}_w)\tr]\tr$, where $\mathbf{Q}$ spans $\operatorname{col}\mathbf{W}_w$. The squared Frobenius norm of its outside rows is $\tau$. This avoids subtracting nearly equal leverages.

Polynomial extrapolation itself is classical, as is acceleration of logarithmically converging fixed-point sequences \cite{sab,osada}. The distinction here is that one measured leverage deficit is an asymptotic coordinate for the scatter, leverages and fitting operator simultaneously; it cancels the logarithmic terms without fitting $\kappa$ and without computing the critical subspace. At positive $\sigma$, use the original groups to form signed $\tau_k$. Define $\mathcal E_{i,j}=(\tau_i\LL_j-\tau_j\LL_i)/(\tau_i-\tau_j)$. Substitution of \eqref{eq:fit} and \eqref{eq:dlimit}, using the hyperbolic addition formula, gives $\mathcal E_{k,2k}\to\LL_*+\phi(3x)\mathcal J$ for $k\sigma\to x>0$. Thus extrapolation should be used before the transition, not after it.

\subsection{Early stopping}\label{sec:stop}
Suppose the target is the noiseless operator $\LL_*$. Before the transition the critical error decreases like $1/k$ while the perturbation drift increases like $k\sigma$. Their balance yields a stopping scale much earlier than $1/\sigma$.
\begin{proposition}[Intermediate stopping laws]\label{prop:stop}
Under the hypotheses of Theorem~\ref{th:trans}, as $\sigma\downarrow0$ with $k\sqrt\sigma\to \xi>0$,
\begin{equation}\label{eq:stop}
 \frac{\LL_k(\sigma)-\LL_*}{\sqrt\sigma}\longrightarrow
       \frac{\first}{\xi}+a\xi\mathcal J.
\end{equation}
For the two-deficit extrapolation \eqref{eq:linex}, let $\mathcal C_2$ be the quadratic coefficient of the unperturbed fit in \eqref{eq:tauSeries}. As $k\sigma^{1/3}\to \xi>0$,
\begin{equation}\label{eq:stop2}
 \frac{\mathcal E_{k,2k}(\sigma)-\LL_*}{\sigma^{2/3}}
 \longrightarrow -\frac{\mathcal C_2}{2s^2\xi^2}+3a\xi\mathcal J .
\end{equation}
Both limits are uniform for the indicated scaled index in compact subsets of $(0,\infty)$.
\end{proposition}
\begin{proof}
From \eqref{eq:trans}, in the intermediate regime $k\to\infty$, $k\sigma\to0$ we have
\[
 q_k=ak\sigma+O(\sigma(1+\log k)+(k\sigma)^3),\qquad
 t_k=\frac{1}{ak}\left[1+O\left(\frac{1+\log k}{k}+(k\sigma)^2\right)\right].
\]
The divided normal equations used in Corollary~\ref{cor:jump} are smooth in $(\zv,t,q)$ near the origin. At $t=0$, $\zv=0$, their solution is exactly $\LL_*+q\mathcal J$, affine in $q$. Also $\zv=t\pv(q)+O(t^2)$ with $\pv(q)=\pv(0)+O(q)$. Taylor expansion therefore gives
\[
 \LL_k=\LL_*+q_k\mathcal J+t_k\first/c+O(t_k^2+t_kq_k).
\]
This proves \eqref{eq:stop}.

For the next order use the critical polynomial $\mathbf p_2(t)$ of Lemma~\ref{lem:jets}. On any initial interval with $q$ bounded, the difference of the perturbed and critical centered maps at the same $(\zv,t)$ is $O(tq)$, since their values at $t=0$ are independent of $q$. The corresponding difference of scale maps is $O(t^2q)$. The defect of $\mathbf p_2$ under the perturbed map is consequently $O(t^3+\sigma)$, and the error contracts as in Lemma~\ref{lem:jets}. Dividing the error inequality by $(t^+)^3+\sigma$ preserves a contraction factor below one, since $t^+/t=1+O(t)$. The bounded error at the fixed entry index gives
\[
 \zv_k=\mathbf p_2(t_k)+O(t_k^3+\sigma).
\]
The smooth normal equations and the deficit formula, with the critical expansion inverted as in Theorem~\ref{th:defex}, now give
\[
 \LL_k=\LL_*+\mathcal C_1\tau_k+\mathcal C_2\tau_k^2
          +q_k\mathcal J+O(t_k^3+\sigma).
\]
Indeed, apart from the affine term $q\mathcal J$, the change from the critical fit at the same $(\zv,t)$ is $O(tq)$; the deficit changes by $O(tq)$ as well. For $k\sigma^{1/3}$ in a compact positive interval, $\tau_k\sim1/(sk)$ and $\tau_{2k}/\tau_k\to1/2$. Substituting in the two-point rule cancels the linear term exactly, leaves $-\mathcal C_2\tau_k\tau_{2k}$, and gives the leading transition term $3ak\sigma\mathcal J$. The remaining errors are $o(\sigma^{2/3})$, proving \eqref{eq:stop2}.
\end{proof}

\topic{Optimal indices and constants.}
Let
\[
\begin{gathered}
 \mathbf{U}_1=\first,\quad \mathbf{V}_1=a\mathcal J,\qquad
 \mathbf{U}_2=-\frac{\mathcal C_2}{2s^2},\quad \mathbf{V}_2=3a\mathcal J,\\
 \mathsf A_j=\|\mathbf{U}_j\|_F,\quad \mathsf B_j=\|\mathbf{V}_j\|_F,\quad
 \mathsf C_j=\langle \mathbf{U}_j,\mathbf{V}_j\rangle_F .
\end{gathered}
\]
The plain rule minimizes $\mathsf A_1^2/\xi^2+2\mathsf C_1+\mathsf B_1^2\xi^2$ over $\xi>0$. The cross term affects the minimum error but not the index. For the full operator $\mathbf{U}_1$ and $\mathbf{V}_1$ cannot be antiparallel: $\mathcal J$ is zero on the outside data, whereas $\first$ is not, by \eqref{eq:constants}. Transversality ensures $\mathsf B_1>0$. In fact there is a fixed $k_{\rm entry}$ such that any minimizing integer of the plain-rule error over all $k\ge k_{\rm entry}$ satisfies
\begin{equation}\label{eq:optstop}
 k_{\rm opt}\sim\sqrt{\frac{\mathsf A_1}{\mathsf B_1\sigma}},\qquad
 \|\LL_{k_{\rm opt}}(\sigma)-\LL_*\|_F\sim
 \sqrt{2\mathsf A_1\mathsf B_1+2\mathsf C_1}\,\sqrt\sigma .
\end{equation}
To justify global minimization on this tail, choose $k_{\rm entry}$ large enough that the unperturbed error is nonzero at every later iterate. Finite-step continuity excludes bounded sequences of indices from the minimum as $\sigma\to0$. For $k\to\infty$ with $k\sigma\to0$ the proof of Proposition~\ref{prop:stop} gives
\[
 \LL_k(\sigma)-\LL_*=\first/k+ak\sigma\mathcal J
                   +o(k^{-1}+k\sigma).
\]
If $k\sqrt\sigma\to0$ or $\infty$ in this regime, one of the two nonzero terms dominates and the error divided by $\sqrt\sigma$ diverges. If $k\sigma$ is bounded away from zero, \eqref{eq:trans} and the divided equations give $\LL_k(\sigma)=\LL_*+\phi(k\sigma)\mathcal J+o(1)$ uniformly, including $k\sigma\to\infty$. Its error is bounded away from zero. Thus a minimizing sequence remains in a compact positive $k\sqrt\sigma$ window; the uniform limit in \eqref{eq:stop} and uniqueness of the positive minimizer prove \eqref{eq:optstop}.

For the two-deficit rule the squared leading coefficient in \eqref{eq:stop2} is instead $\mathsf A_2^2\xi^{-4}+2\mathsf C_2\xi^{-1}+\mathsf B_2^2\xi^2$. If $\mathsf A_2>0$, $\mathsf B_2>0$, differentiation gives the unique positive minimizer
\begin{equation}\label{eq:optextra}
 \boxed{\displaystyle
 \xi_*^3=\frac{\mathsf C_2+\sqrt{\mathsf C_2^2+8\mathsf A_2^2\mathsf B_2^2}}
                 {2\mathsf B_2^2}.}
\end{equation}
In the intermediate window the optimal base index is asymptotic to $\xi_*\sigma^{-1/3}$ (the largest iteration index is $2k$), and the minimum leading error is
\[
 \sigma^{2/3}\sqrt{\mathsf A_2^2\xi_*^{-4}+2\mathsf C_2\xi_*^{-1}
                              +\mathsf B_2^2\xi_*^2}.
\]
Unlike the plain rule, the cross term affects the optimal base index. Exact cancellation, or a zero leading coefficient, changes the error order and may change the appropriate scale. No claim of a global two-deficit minimum near a vanishing interpolation denominator is required. The stopping formulas are oracle estimates, not a data-driven selection criterion. In contrast to acceleration toward an exactly scaled perturbed matrix (as in \cite{ag}), the objective here is fidelity to the \emph{unperturbed} fitting operator: continued convergence can worsen that error. The profiles \eqref{eq:stop}--\eqref{eq:stop2} quantify the benefit of stopping before equilibration, rather than simply accelerating the perturbed fixed-point iteration.

More generally, let $\mathcal E^{[p]}_k$ use $p+1$ deficit nodes at $k,2k,\ldots,(p+1)k$. If $k\sigma^{1/(p+2)}\to\xi>0$, the same argument with $\mathbf p_{p+1}$ gives
\[
 \frac{\mathcal E^{[p]}_k-\LL_*}{\sigma^{(p+1)/(p+2)}}\longrightarrow
 \frac{(-1)^p\mathcal C_{p+1}}{(p+1)!s^{p+1}\xi^{p+1}}
    +\frac{(p+1)(p+2)}2 a\xi\mathcal J .
\]
The critical term is the interpolated $(p+1)$st power at zero. The limiting weights are $\omega_j=(-1)^{p+1-j}j^p/[(j-1)!(p+1-j)!]$; taking their sum weighted by $j$ gives $(p+1)(p+2)/2$ by the finite-difference identity for $j^{p+1}$. Increasing degree improves the formal error scale but costs interpolation stability.

\subsection{Example and stopping profiles}
\begin{figure}[!htbp]
\centering
\begin{tikzpicture}[x=1.0in,y=.55in,font=\small]
\definecolor{StopPurple}{HTML}{7355A2}
\coordinate (lowerleft) at (0,0);
\coordinate (upperright) at (5.477121,4.812913);
\begin{scope}
\clip (lowerleft) rectangle (upperright);
\foreach \x in {0,...,5} {\draw[Hair!55,line width=.3pt] (\x,0)--(\x,4.812913);}
\foreach \y in {-4,...,0} {\draw[Hair!55,line width=.3pt] (0,{\y+4.698970})--(5.477121,{\y+4.698970});}
\draw[Dim,line width=1.1pt,line join=round] plot coordinates {
(0.000000,4.249347) (0.301030,4.035936) (0.477121,3.920252) (0.602060,3.844975) (0.698970,3.786976)
(0.778151,3.737789) (0.845098,3.694152) (0.903090,3.654589) (0.954243,3.618278) (1.000000,3.584685)
(1.041393,3.553415) (1.079181,3.524168) (1.113943,3.496697) (1.146128,3.470802) (1.176091,3.446316)
(1.204120,3.423096) (1.230449,3.401020) (1.255273,3.379982) (1.278754,3.359892) (1.301030,3.340669)
(1.322219,3.322243) (1.361728,3.287537) (1.380211,3.271153) (1.397940,3.255355) (1.414973,3.240101)
(1.447158,3.211089) (1.462398,3.197268) (1.477121,3.183868) (1.505150,3.158232) (1.531479,3.134008)
(1.544068,3.122379) (1.568202,3.100005) (1.591065,3.078716) (1.612784,3.058412) (1.633468,3.039007)
(1.662758,3.011422) (1.681241,2.993951) (1.698970,2.977151) (1.724276,2.953102) (1.748188,2.930307)
(1.770852,2.908641) (1.792392,2.887998) (1.812913,2.868287) (1.832509,2.849427) (1.857332,2.825485)
(1.875061,2.808352) (1.897627,2.786507) (1.919078,2.765704) (1.939519,2.745848) (1.963788,2.722235)
(1.986772,2.699836) (2.008600,2.678531) (2.029384,2.658220) (2.049218,2.638814) (2.071882,2.616612)
(2.093422,2.595488) (2.117271,2.572071) (2.136721,2.552956) (2.161368,2.528708) (2.181844,2.508546)
(2.204120,2.486592) (2.225309,2.465692) (2.247973,2.443320) (2.269513,2.422043) (2.290035,2.401757)
(2.311754,2.380274) (2.334454,2.357808) (2.356026,2.336445) (2.378398,2.314277) (2.399674,2.293185)
(2.421604,2.271433) (2.444045,2.249165) (2.465383,2.227981) (2.487138,2.206375) (2.509203,2.184453)
(2.531479,2.162312) (2.552668,2.141244) (2.574031,2.119997) (2.596597,2.097547) (2.618048,2.076199)
(2.639486,2.054858) (2.661813,2.032628) (2.683947,2.010583) (2.705864,1.988749) (2.727541,1.967150)
(2.748963,1.945800) (2.770852,1.923981) (2.792392,1.902506) (2.814248,1.880712) (2.836324,1.858695)
(2.857935,1.837138) (2.880242,1.814884) (2.902003,1.793172) (2.923762,1.771458) (2.945469,1.749794)
(2.967080,1.728224) (2.989005,1.706337) (3.010724,1.684654) (3.032619,1.662793) (3.054613,1.640831)
(3.076276,1.619198) (3.098298,1.597205) (3.119915,1.575613) (3.141763,1.553791) (3.163758,1.531820)
(3.185542,1.510058) (3.207365,1.488255) (3.229170,1.466470) (3.250908,1.444751) (3.272770,1.422906)
(3.294466,1.401226) (3.316390,1.379318) (3.338257,1.357465) (3.360025,1.335710) (3.381837,1.313911)
(3.403635,1.292125) (3.425371,1.270400) (3.447313,1.248469) (3.469085,1.226706) (3.490941,1.204860)
(3.512684,1.183125) (3.534534,1.161284) (3.556303,1.139523) (3.578181,1.117652) (3.599992,1.095847)
(3.621799,1.074046) (3.643650,1.052202) (3.665393,1.030464) (3.687261,1.008601) (3.709100,0.986767)
(3.730863,0.965009) (3.752740,0.943136) (3.774517,0.921363) (3.796366,0.899518) (3.818160,0.877727)
(3.839981,0.855910) (3.861773,0.834120) (3.883605,0.812292) (3.905418,0.790481) (3.927268,0.768634)
(3.949048,0.746856) (3.970904,0.725002) (3.992686,0.703222) (4.014521,0.681390) (4.036349,0.659563)
(4.058160,0.637753) (4.079977,0.615939) (4.101781,0.594135) (4.123623,0.572295) (4.145414,0.550505)
(4.167258,0.528662) (4.189069,0.506853) (4.210880,0.485042) (4.232691,0.463232) (4.254524,0.441400)
(4.276347,0.419578) (4.298154,0.397772) (4.319980,0.375947) (4.341791,0.354137) (4.363612,0.332316)
(4.385428,0.310501) (4.407238,0.288691) (4.429057,0.266872) (4.450880,0.245050) (4.472698,0.223232)
(4.494516,0.201414) (4.516337,0.179594) (4.538159,0.157772) (4.559966,0.135965) (4.581790,0.114141)
(4.603610,0.092322) (4.625426,0.070507) (4.647246,0.048686) (4.669056,0.026876) (4.690878,0.005055)
(4.712700,-0.016767) (4.734512,-0.038579) (4.756332,-0.060399) (4.778151,-0.082218)
};
\draw[Rust,line width=1.1pt,line join=round] plot coordinates {
(0.000000,4.249500) (0.301030,4.036594) (0.477121,3.921802) (0.602060,3.847955) (0.698970,3.792082)
(0.778151,3.745906) (0.845098,3.706376) (0.903090,3.672227) (0.954243,3.642838) (1.000000,3.617842)
(1.041393,3.596974) (1.079181,3.580004) (1.113943,3.566696) (1.146128,3.556796) (1.176091,3.550024)
(1.204120,3.546081) (1.230449,3.544652) (1.255273,3.545420) (1.278754,3.548078) (1.301030,3.552333)
(1.322219,3.557919) (1.342423,3.564594) (1.361728,3.572147) (1.380211,3.580394) (1.397940,3.589178)
(1.414973,3.598367) (1.431364,3.607849) (1.447158,3.617533) (1.462398,3.627343) (1.477121,3.637217)
(1.491362,3.647105) (1.505150,3.656967) (1.518514,3.666769) (1.531479,3.676487) (1.544068,3.686099)
(1.556303,3.695591) (1.568202,3.704950) (1.579784,3.714166) (1.591065,3.723234) (1.602060,3.732148)
(1.612784,3.740906) (1.633468,3.757947) (1.643453,3.766230) (1.653213,3.774355) (1.662758,3.782324)
(1.672098,3.790140) (1.681241,3.797803) (1.698970,3.812684) (1.707570,3.819907) (1.716003,3.826989)
(1.732394,3.840741) (1.740363,3.847417) (1.755875,3.860385) (1.763428,3.866682) (1.778151,3.878918)
(1.785330,3.884862) (1.799341,3.896416) (1.812913,3.907542) (1.819544,3.912951) (1.832509,3.923472)
(1.845098,3.933612) (1.857332,3.943390) (1.869232,3.952820) (1.875061,3.957410) (1.886491,3.966349)
(1.897627,3.974977) (1.913814,3.987367) (1.924279,3.995277) (1.934498,4.002920) (1.944483,4.010307)
(1.959041,4.020930) (1.968483,4.027721) (1.977724,4.034289) (1.991226,4.043744) (2.000000,4.049793)
(2.012837,4.058506) (2.025306,4.066805) (2.037426,4.074712) (2.049218,4.082250) (2.056905,4.087079)
(2.068186,4.094042) (2.082785,4.102828) (2.093422,4.109065) (2.103804,4.115017) (2.113943,4.120699)
(2.127105,4.127874) (2.136721,4.132973) (2.149219,4.139415) (2.161368,4.145475) (2.170262,4.149782)
(2.181844,4.155228) (2.193125,4.160352) (2.206826,4.166335) (2.217484,4.170805) (2.227887,4.175014)
(2.240549,4.179930) (2.250420,4.183605) (2.262451,4.187898) (2.274158,4.191880) (2.285557,4.195575)
(2.296665,4.199003) (2.307496,4.202183) (2.318063,4.205134) (2.330414,4.208397) (2.340444,4.210900)
(2.352183,4.213668) (2.363612,4.216199) (2.374748,4.218513) (2.387390,4.220963) (2.397940,4.222869)
(2.409933,4.224888) (2.419956,4.226458) (2.431364,4.228121) (2.442480,4.229619) (2.454845,4.231151)
(2.465383,4.232349) (2.477121,4.233574)
};
\fill[Rust] (1.230449,3.544652) circle[radius=2.2pt];
\draw[Blue,line width=1.1pt,line join=round] plot coordinates {
(0.000000,4.249348) (0.301030,4.035942) (0.477121,3.920267) (0.602060,3.845005) (0.698970,3.787028)
(0.778151,3.737871) (0.845098,3.694278) (0.903090,3.654773) (0.954243,3.618540) (1.000000,3.585045)
(1.041393,3.553901) (1.079181,3.524809) (1.113943,3.497529) (1.146128,3.471867) (1.176091,3.447658)
(1.204120,3.424767) (1.230449,3.403078) (1.255273,3.382491) (1.278754,3.362921) (1.301030,3.344296)
(1.322219,3.326552) (1.342423,3.309632) (1.361728,3.293490) (1.380211,3.278084) (1.397940,3.263375)
(1.414973,3.249332) (1.431364,3.235926) (1.447158,3.223132) (1.462398,3.210928) (1.477121,3.199294)
(1.491362,3.188212) (1.505150,3.177666) (1.518514,3.167641) (1.544068,3.149104) (1.556303,3.140568)
(1.568202,3.132507) (1.591065,3.117764) (1.602060,3.111064) (1.612784,3.104799) (1.623249,3.098959)
(1.633468,3.093535) (1.643453,3.088516) (1.653213,3.083894) (1.662758,3.079659) (1.672098,3.075800)
(1.681241,3.072307) (1.690196,3.069170) (1.698970,3.066378) (1.707570,3.063919) (1.716003,3.061784)
(1.724276,3.059961) (1.732394,3.058438) (1.740363,3.057205) (1.748188,3.056249) (1.755875,3.055560)
(1.763428,3.055127) (1.770852,3.054937) (1.778151,3.054980) (1.785330,3.055245) (1.792392,3.055722)
(1.799341,3.056398) (1.806180,3.057265) (1.812913,3.058312) (1.819544,3.059530) (1.826075,3.060907)
(1.832509,3.062437) (1.838849,3.064108) (1.845098,3.065914) (1.851258,3.067845) (1.857332,3.069893)
(1.863323,3.072052) (1.869232,3.074313) (1.875061,3.076670) (1.880814,3.079116) (1.886491,3.081644)
(1.892095,3.084249) (1.897627,3.086925) (1.903090,3.089667) (1.908485,3.092468) (1.913814,3.095326)
(1.919078,3.098234) (1.924279,3.101188) (1.929419,3.104185) (1.934498,3.107221) (1.939519,3.110291)
(1.944483,3.113393) (1.949390,3.116523) (1.954243,3.119678) (1.959041,3.122855) (1.968483,3.129266)
(1.986772,3.142249) (2.000000,3.152064) (2.017033,3.165174) (2.033424,3.178239) (2.049218,3.191198)
(2.064458,3.204009) (2.079181,3.216638) (2.096910,3.232138) (2.110590,3.244289) (2.127105,3.259154)
(2.143015,3.273651) (2.158362,3.287779) (2.176091,3.304249) (2.190332,3.317580) (2.206826,3.333117)
(2.222716,3.348170) (2.238046,3.362757) (2.255273,3.379215) (2.269513,3.392863) (2.285557,3.408278)
(2.303196,3.425263) (2.318063,3.439602) (2.334454,3.455429) (2.350248,3.470692) (2.365488,3.485426)
(2.382017,3.501407) (2.397940,3.516800) (2.413300,3.531641) (2.429752,3.547525) (2.445604,3.562813)
(2.460898,3.577545) (2.477121,3.593147) (2.492760,3.608161) (2.509203,3.623913) (2.525045,3.639054)
(2.540329,3.653626) (2.556303,3.668810) (2.571709,3.683411) (2.587711,3.698525) (2.604226,3.714063)
(2.620136,3.728970) (2.635484,3.743287) (2.651278,3.757952) (2.667453,3.772892) (2.683047,3.787216)
(2.698970,3.801754) (2.715167,3.816446) (2.730782,3.830511) (2.746634,3.844683) (2.762679,3.858911)
(2.778874,3.873148) (2.794488,3.886745) (2.810233,3.900322) (2.826075,3.913838) (2.841985,3.927256)
(2.857935,3.940543) (2.873902,3.953668) (2.889862,3.966603) (2.905796,3.979321) (2.921166,3.991395)
(2.937518,4.004019) (2.953276,4.015960) (2.968950,4.027605) (2.984977,4.039266) (3.000868,4.050567)
(3.016616,4.061501) (3.032619,4.072331) (3.048442,4.082749) (3.064458,4.092990) (3.080266,4.102788)
(3.096215,4.112353) (3.111934,4.121455) (3.127753,4.130280) (3.143639,4.138799) (3.159567,4.146988)
(3.175512,4.154825) (3.191451,4.162296) (3.207096,4.169271) (3.222976,4.175988) (3.239049,4.182411)
(3.254790,4.188338) (3.270679,4.193957) (3.286681,4.199251) (3.302547,4.204144) (3.318272,4.208649)
(3.334253,4.212885) (3.350054,4.216742) (3.366049,4.220323) (3.381837,4.223551) (3.397766,4.226510)
(3.413635,4.229176) (3.429429,4.231564) (3.445293,4.233712) (3.461198,4.235629) (3.477121,4.237328)
};
\fill[Blue] (1.770852,3.054937) circle[radius=2.2pt];
\draw[Sea,line width=1.1pt,line join=round] plot coordinates {
(0.000000,4.249347) (0.301030,4.035936) (0.477121,3.920252) (0.602060,3.844975) (0.698970,3.786977)
(0.778151,3.737789) (0.845098,3.694153) (0.903090,3.654590) (0.954243,3.618281) (1.000000,3.584688)
(1.041393,3.553420) (1.079181,3.524174) (1.113943,3.496705) (1.146128,3.470813) (1.176091,3.446330)
(1.204120,3.423113) (1.230449,3.401040) (1.255273,3.380007) (1.278754,3.359923) (1.301030,3.340706)
(1.322219,3.322286) (1.342423,3.304602) (1.361728,3.287598) (1.397940,3.255436) (1.414973,3.240195)
(1.431364,3.225465) (1.447158,3.211213) (1.477121,3.184028) (1.491362,3.171044) (1.518514,3.146181)
(1.531479,3.134263) (1.556303,3.111365) (1.579784,3.089619) (1.591065,3.079144) (1.612784,3.058929)
(1.633468,3.039627) (1.653213,3.021162) (1.672098,3.003469) (1.698970,2.978253) (1.716003,2.962253)
(1.740363,2.939362) (1.755875,2.924787) (1.778151,2.903871) (1.799341,2.884008) (1.819544,2.865115)
(1.838849,2.847123) (1.863323,2.824427) (1.880814,2.808310) (1.903090,2.787941) (1.924279,2.768772)
(1.944483,2.750725) (1.963788,2.733737) (1.982271,2.717753) (2.004321,2.699115) (2.025306,2.681894)
(2.045323,2.666024) (2.064458,2.651450) (2.086360,2.635599) (2.096910,2.628320) (2.103804,2.623702)
(2.107210,2.621461) (2.110590,2.619266) (2.117271,2.615012) (2.123852,2.610936) (2.127105,2.608964)
(2.130334,2.607036) (2.136721,2.603309) (2.143015,2.599752) (2.146128,2.598037) (2.149219,2.596364)
(2.155336,2.593140) (2.161368,2.590080) (2.167317,2.587180) (2.173186,2.584437) (2.178977,2.581848)
(2.184691,2.579412) (2.187521,2.578250) (2.190332,2.577125) (2.195900,2.574985) (2.201397,2.572988)
(2.206826,2.571132) (2.212188,2.569414) (2.217484,2.567831) (2.222716,2.566381) (2.227887,2.565059)
(2.232996,2.563864) (2.238046,2.562793) (2.243038,2.561841) (2.247973,2.561008) (2.252853,2.560288)
(2.257679,2.559681) (2.262451,2.559182) (2.267172,2.558788) (2.269513,2.558630) (2.271842,2.558497)
(2.276462,2.558306) (2.281033,2.558212) (2.285557,2.558212) (2.290035,2.558303) (2.294466,2.558482)
(2.298853,2.558747) (2.303196,2.559095) (2.307496,2.559523) (2.309630,2.559766) (2.311754,2.560028)
(2.315970,2.560608) (2.320146,2.561260) (2.324282,2.561982) (2.328380,2.562771) (2.330414,2.563190)
(2.332438,2.563624) (2.336460,2.564540) (2.340444,2.565516) (2.344392,2.566550) (2.348305,2.567639)
(2.350248,2.568203) (2.352183,2.568781) (2.356026,2.569975) (2.359835,2.571217) (2.363612,2.572507)
(2.367356,2.573841) (2.371068,2.575219) (2.374748,2.576638) (2.378398,2.578097) (2.382017,2.579594)
(2.385606,2.581126) (2.389166,2.582693) (2.392697,2.584293) (2.396199,2.585924) (2.399674,2.587585)
(2.403121,2.589275) (2.406540,2.590991) (2.409933,2.592733) (2.411620,2.593614) (2.413300,2.594500)
(2.416641,2.596289) (2.419956,2.598100) (2.423246,2.599932) (2.426511,2.601784) (2.429752,2.603654)
(2.432969,2.605541) (2.436163,2.607445) (2.439333,2.609364) (2.442480,2.611298) (2.445604,2.613246)
(2.448706,2.615206) (2.451786,2.617178) (2.453318,2.618168) (2.454845,2.619161) (2.457882,2.621155)
(2.460898,2.623158) (2.474216,2.632272) (2.494155,2.646674) (2.514548,2.662242) (2.535294,2.678831)
(2.555094,2.695275) (2.576341,2.713488) (2.596597,2.731316) (2.617000,2.749664) (2.637490,2.768421)
(2.658011,2.787489) (2.678518,2.806778) (2.698970,2.826212) (2.719331,2.845722) (2.739572,2.865252)
(2.759668,2.884751) (2.780317,2.904883) (2.800717,2.924850) (2.821514,2.945271) (2.841359,2.964810)
(2.862131,2.985304) (2.882525,3.005459) (2.903090,3.025814) (2.923244,3.045783) (2.943989,3.066355)
(2.964260,3.086470) (2.984527,3.106592) (3.005181,3.127102) (3.025715,3.147499) (3.046105,3.167752)
(3.066699,3.188207) (3.087071,3.208438) (3.107549,3.228769) (3.127753,3.248820) (3.148294,3.269198)
(3.168792,3.289521) (3.189209,3.309751) (3.209515,3.329856) (3.230193,3.350313) (3.250420,3.370304)
(3.270912,3.390536) (3.291369,3.410710) (3.311754,3.430787) (3.332236,3.450932) (3.352761,3.471085)
(3.373096,3.491017) (3.393575,3.511052) (3.414137,3.531126) (3.434569,3.551025) (3.454997,3.570870)
(3.475381,3.590615) (3.495822,3.610355) (3.516271,3.630036) (3.536685,3.649610) (3.557146,3.669149)
(3.577607,3.688599) (3.598024,3.707912) (3.618466,3.727145) (3.638988,3.746338) (3.659346,3.765253)
(3.679791,3.784116) (3.700271,3.802863) (3.720738,3.821438) (3.741152,3.839791) (3.761627,3.858013)
(3.782042,3.875978) (3.802500,3.893760) (3.822952,3.911300) (3.843357,3.928546) (3.863799,3.945547)
(3.884285,3.962290) (3.904716,3.978670) (3.925157,3.994722) (3.945567,4.010389) (3.966048,4.025727)
(3.986458,4.040605) (4.006936,4.055103) (4.027350,4.069102) (4.047820,4.082663) (4.068260,4.095705)
(4.088703,4.108230) (4.109140,4.120211) (4.129593,4.131645) (4.150019,4.142491) (4.170467,4.152761)
(4.190920,4.162435) (4.211361,4.171499) (4.231801,4.179954) (4.252246,4.187801) (4.272677,4.195038)
(4.293119,4.201681) (4.313572,4.207742) (4.334011,4.213228) (4.354454,4.218165) (4.374895,4.222574)
(4.395344,4.226484) (4.415791,4.229922) (4.436242,4.232921) (4.456685,4.235511) (4.477121,4.237729)
};
\fill[Sea] (2.283301,2.558201) circle[radius=2.2pt];
\draw[StopPurple,line width=1.1pt,line join=round] plot coordinates {
(0.000000,4.249347) (0.301030,4.035936) (0.477121,3.920252) (0.602060,3.844975) (0.698970,3.786976)
(0.778151,3.737789) (0.845098,3.694152) (0.903090,3.654589) (0.954243,3.618278) (1.000000,3.584685)
(1.041393,3.553416) (1.079181,3.524168) (1.113943,3.496697) (1.146128,3.470802) (1.176091,3.446316)
(1.204120,3.423096) (1.230449,3.401020) (1.255273,3.379982) (1.278754,3.359892) (1.301030,3.340669)
(1.322219,3.322243) (1.342423,3.304551) (1.380211,3.271154) (1.397940,3.255355) (1.431364,3.225358)
(1.447158,3.211090) (1.477121,3.183870) (1.505150,3.158234) (1.531479,3.134011) (1.556303,3.111052)
(1.579784,3.089235) (1.602060,3.068451) (1.623249,3.048608) (1.653213,3.020433) (1.672098,3.002608)
(1.698970,2.977162) (1.724276,2.953116) (1.748188,2.930324) (1.778151,2.901673) (1.799341,2.881356)
(1.826075,2.855658) (1.851258,2.831391) (1.875061,2.808405) (1.903090,2.781281) (1.924279,2.760737)
(1.949390,2.736352) (1.977724,2.708792) (2.000000,2.687092) (2.025306,2.662413) (2.049218,2.639069)
(2.075547,2.613344) (2.100371,2.589075) (2.127105,2.562928) (2.152288,2.538296) (2.176091,2.515022)
(2.201397,2.490295) (2.225309,2.466958) (2.250420,2.442496) (2.276462,2.417192) (2.301030,2.393405)
(2.326336,2.369017) (2.350248,2.346110) (2.376577,2.321086) (2.401401,2.297736) (2.426511,2.274418)
(2.450249,2.252726) (2.475671,2.229965) (2.501059,2.207833) (2.526339,2.186528) (2.551450,2.166250)
(2.576341,2.147201) (2.598791,2.131089) (2.600973,2.129583) (2.606381,2.125899) (2.613842,2.120937)
(2.621176,2.116199) (2.626340,2.112950) (2.628389,2.111681) (2.635484,2.107379) (2.642465,2.103290)
(2.649335,2.099410) (2.651278,2.098339) (2.656098,2.095736) (2.662758,2.092263) (2.669317,2.088990)
(2.675778,2.085910) (2.682145,2.083022) (2.688420,2.080321) (2.694605,2.077804) (2.700704,2.075466)
(2.706718,2.073304) (2.712650,2.071314) (2.718502,2.069491) (2.724276,2.067833) (2.725912,2.067389)
(2.729974,2.066335) (2.735599,2.064992) (2.741152,2.063802) (2.746634,2.062759) (2.751279,2.061980)
(2.752048,2.061860) (2.757396,2.061101) (2.762679,2.060477) (2.767898,2.059985) (2.773055,2.059621)
(2.775974,2.059468) (2.778151,2.059380) (2.783189,2.059259) (2.788168,2.059254) (2.793092,2.059360)
(2.797960,2.059574) (2.801404,2.059792) (2.802774,2.059893) (2.807535,2.060312) (2.812245,2.060828)
(2.816904,2.061437) (2.821514,2.062136) (2.826075,2.062920) (2.830589,2.063788) (2.835056,2.064735)
(2.839478,2.065758) (2.843855,2.066853) (2.848189,2.068019) (2.851258,2.068893) (2.852480,2.069252)
(2.856729,2.070549) (2.860937,2.071906) (2.865104,2.073322) (2.869232,2.074794) (2.873321,2.076318)
(2.876218,2.077439) (2.877371,2.077894) (2.881385,2.079517) (2.885361,2.081186) (2.889302,2.082898)
(2.893207,2.084652) (2.897077,2.086444) (2.900913,2.088274) (2.904716,2.090139) (2.908485,2.092037)
(2.912222,2.093966) (2.915927,2.095925) (2.919601,2.097912) (2.923244,2.099925) (2.926342,2.101671)
(2.926857,2.101963) (2.930440,2.104024) (2.933993,2.106107) (2.937518,2.108210) (2.941014,2.110332)
(2.944483,2.112472) (2.947924,2.114629) (2.951338,2.116800) (2.954725,2.118987) (2.958086,2.121186)
(2.961421,2.123397) (2.976350,2.133635) (3.001301,2.151877) (3.026125,2.171239) (3.051153,2.191787)
(3.076276,2.213273) (3.101059,2.235159) (3.126131,2.257872) (3.151370,2.281207) (3.176091,2.304435)
(3.201124,2.328256) (3.226342,2.352501) (3.251151,2.376545) (3.276232,2.401008) (3.301247,2.425532)
(3.326336,2.450227) (3.351216,2.474796) (3.376394,2.499723) (3.401401,2.524528) (3.426349,2.549316)
(3.451326,2.574164) (3.476397,2.599129) (3.501333,2.623980) (3.526339,2.648915) (3.551328,2.673844)
(3.576341,2.698807) (3.601408,2.723829) (3.626443,2.748825) (3.651375,2.773721) (3.676419,2.798731)
(3.701395,2.823673) (3.726483,2.848727) (3.751433,2.873643) (3.776483,2.898656) (3.801472,2.923606)
(3.826464,2.948555) (3.851503,2.973548) (3.876507,2.998500) (3.901513,3.023449) (3.926497,3.048370)
(3.951532,3.073334) (3.976533,3.098257) (4.001561,3.123195) (4.026574,3.148110) (4.051577,3.173001)
(4.076568,3.197867) (4.101575,3.222735) (4.126586,3.247588) (4.151615,3.272441) (4.176612,3.297240)
(4.201616,3.322022) (4.226626,3.346783) (4.251638,3.371516) (4.276646,3.396210) (4.301659,3.420873)
(4.326684,3.445504) (4.351680,3.470060) (4.376686,3.494571) (4.401711,3.519041) (4.426706,3.543417)
(4.451725,3.567741) (4.476730,3.591968) (4.501744,3.616111) (4.526753,3.640146) (4.551767,3.664071)
(4.576767,3.687854) (4.601778,3.711504) (4.626792,3.734998) (4.651801,3.758310) (4.676812,3.781429)
(4.701818,3.804325) (4.726833,3.826989) (4.751841,3.849381) (4.776854,3.871484) (4.801863,3.893262)
(4.826871,3.914685) (4.851882,3.935722) (4.876887,3.956330) (4.901899,3.976483) (4.926908,3.996131)
(4.951920,4.015240) (4.976927,4.033760) (5.001937,4.051655) (5.026946,4.068879) (5.051955,4.085392)
(5.076968,4.101154) (5.101977,4.116124) (5.126985,4.130267) (5.151995,4.143557) (5.177005,4.155966)
(5.202014,4.167477) (5.227025,4.178079) (5.252035,4.187769) (5.277043,4.196552) (5.302054,4.204445)
(5.327062,4.211470) (5.352072,4.217661) (5.377082,4.223059) (5.402093,4.227712) (5.427101,4.231675)
(5.452112,4.235007) (5.477121,4.237771)
};
\fill[StopPurple] (2.786041,2.059242) circle[radius=2.2pt];
\draw[black,dashed,line width=.75pt] (0.301030,4.394903)--(5.477121,-0.781188);
\end{scope}
\draw[black,line width=.6pt] (lowerleft) rectangle (upperright);
\foreach \x in {0,...,5} {\draw (\x,0)--++(0,-3pt) node[below=1pt] {$10^{\x}$};}
\foreach \y in {-4,...,0} {\draw (0,{\y+4.698970})--++(-3pt,0) node[left=1pt] {$10^{\y}$};}
\node[below=19pt] at (2.738561,0) {Iteration $k$};
\node[rotate=90,anchor=south] at (-.49,2.406457) {$\|\LL_k(\sigma)-\LL_*\|_F$};
\begin{scope}[shift={(.10,.12)}]
\draw[Hair,fill=white,rounded corners=1.5pt] (0,0) rectangle (1.96,.81);
\draw[Dim,line width=1.1pt] (0.090,0.650)--++(.22,0) node[right=2pt,font=\scriptsize] {$ \sigma=0 $};
\draw[Rust,line width=1.1pt] (0.090,0.410)--++(.22,0) node[right=2pt,font=\scriptsize] {$ \sigma=10^{-2} $};
\draw[Blue,line width=1.1pt] (0.090,0.170)--++(.22,0) node[right=2pt,font=\scriptsize] {$ \sigma=10^{-3} $};
\draw[Sea,line width=1.1pt] (1.080,0.650)--++(.22,0) node[right=2pt,font=\scriptsize] {$ \sigma=10^{-4} $};
\draw[StopPurple,line width=1.1pt] (1.080,0.410)--++(.22,0) node[right=2pt,font=\scriptsize] {$ \sigma=10^{-5} $};
\draw[black,dashed,line width=.75pt] (1.080,0.170)--++(.22,0) node[right=2pt,font=\scriptsize] {$ \|\Delta\mathbf L\|_F/k $};
\end{scope}
\end{tikzpicture}
\caption{Frobenius error in the full fit relative to the unperturbed limit for system A, with the perturbation \eqref{eq:tiltA}. The marked minima occur before the order-one transition; the late plateau is the limiting jump. The noiseless error continues to decay at rate $1/k$.}\label{fig:stopping}
\end{figure}
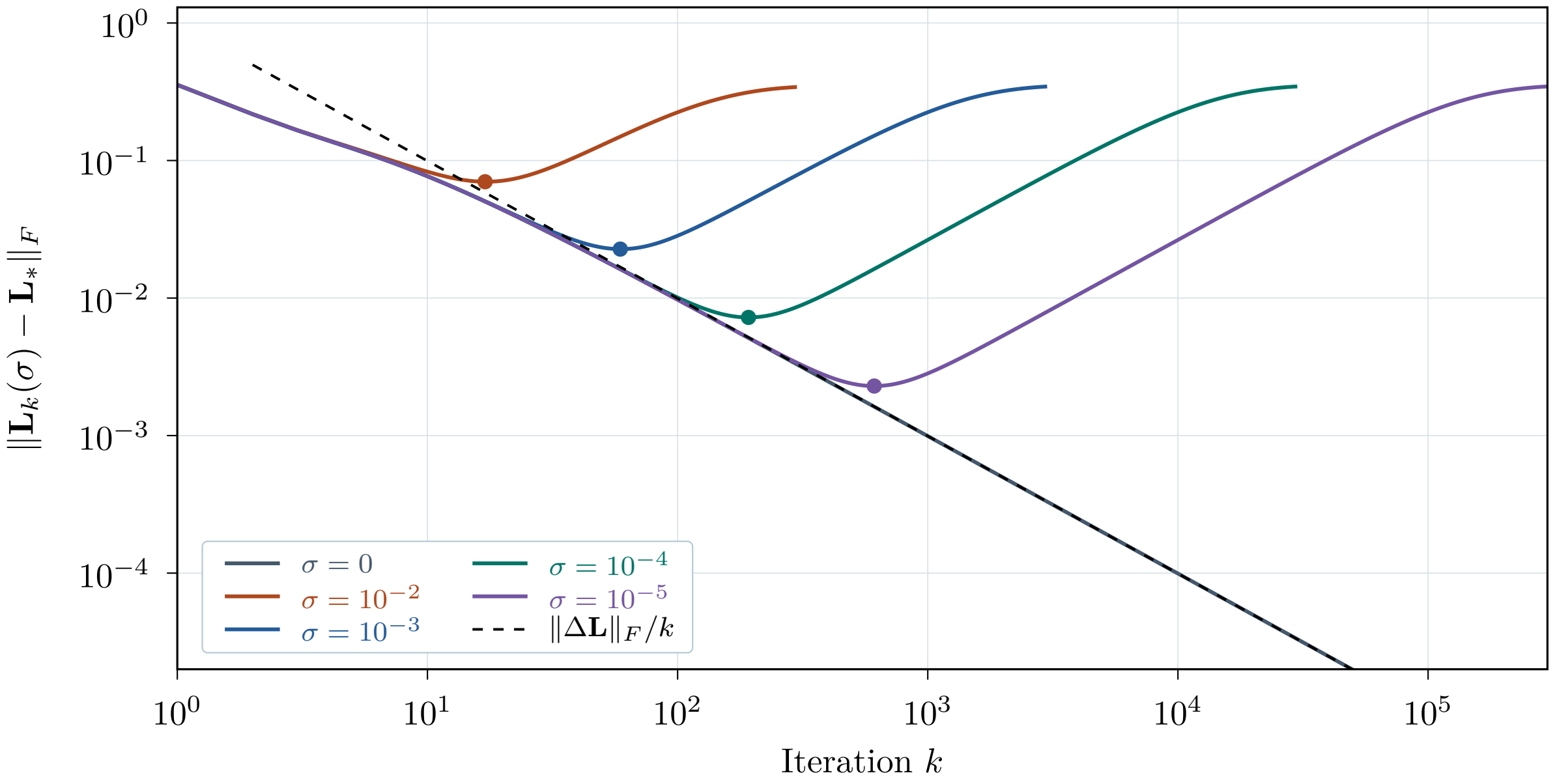

For system A in \eqref{eq:tiltA}, direct use of \eqref{eq:delta} gives $\|\first\|_F=\sqrt{71/72}\simeq0.993031$ and $a\|\mathcal J\|_F=3\sqrt2/16$. To compute the quadratic coefficient, normalize the repeated-row weights to one in the unperturbed symmetric orbit. Set $\lambda=2w_5=2w_6$, $w_3=\lambda\eta_3$, $w_4=\lambda\eta_4$. Matching the weight-ratio update on the slow curve gives
\[
 \eta_3=1-\lambda/4-\lambda^2/8+O(\lambda^3),\quad
 \eta_4=1+\lambda/4+\lambda^2/8+O(\lambda^3),\quad
 \tau=\lambda/4-3\lambda^2/32+O(\lambda^3).
\]
Expanding \eqref{eq:tri} and inverting the last relation yields
\[
 \mathcal C_2=\frac38\begin{pmatrix}0&0&0&0&0&0\\-1&-1&-2&0&1&1\\0&0&0&2&-1&1\end{pmatrix},\qquad
 \|\mathcal C_2\|_F^2=63/32 .
\]
Consequently $\mathsf A_2=\sqrt{14}/12$, $\mathsf B_2=9\sqrt2/16$, and $\mathsf C_1=\mathsf C_2=0$ by symmetry (the perturbation is antisymmetric in the first two rows). Table~\ref{tab:stopping} compares the predictions with complete integer sweeps through $3/\sigma$ (for two nodes, $2k\le3/\sigma$ and adequately separated deficits). Figure~\ref{fig:stopping} shows the critical decay, its minimum and the subsequent order-one jump.
\begin{table}[htbp]
\centering\small
\caption{Integer stopping minima for system A. For extrapolation $k$ is the base index.}\label{tab:stopping}
\begin{tabular}{@{}r rrr rrr@{}}\toprule
&\multicolumn{3}{c}{Plain fit}&\multicolumn{3}{c}{Two deficits}\\
\cmidrule(lr){2-4}\cmidrule(lr){5-7}
$\sigma$ & $k$ & $k\sqrt\sigma$ & error/$\sqrt\sigma$ & $k$ & $k\sigma^{1/3}$ & error/$\sigma^{2/3}$\\\midrule
$10^{-4}$ &192&1.92000&.723154 &18&.835486&.873151\\
$10^{-5}$ &611&1.93215&.724890 &39&.840230&.831685\\
$10^{-6}$ &1934&1.93400&.725441 &83&.830000&.814603\\\midrule
Theory &&1.93519&.725696 &&.821461&.800331\\\bottomrule
\end{tabular}
\end{table}

\FloatBarrier

\section{Conclusions and a several-block conjecture}
A unique critical subspace gives a single slow scale. Its scalar recurrence yields a dimension-only leading deficit and an explicit logarithmic coefficient common to the scatter, leverages and fit. The same coefficient controls the time displacement in the perturbed transition, uniformly in the iteration index. For two connected Sinkhorn blocks with general positive marginals this gives the constants beyond the known inverse-linear rate, and the critical-to-geometric crossover including the gap's dependence on the size of the opening entries. In fitting, the limits of vanishing perturbation and long iteration need not commute; the stopping and deficit-extrapolation laws quantify how to approximate the unperturbed fit.

For several blocks, suppose a nonnegative matrix has connected, exactly scalable diagonal blocks of positive matched masses $M_1,\ldots,M_l$. Assume the directed graph of its nonzero off-diagonal blocks is acyclic, with at least one edge (equivalently the blocks can be topologically ordered). Write $j\to i$ when the block with row group $j$ and column group $i$ is nonzero. Such blocks necessarily fade at the limiting scaling. The following optimization determines a canonical grading:
\begin{equation}\label{eq:grading}
 \mathbf{h}=\argmin_{\mathbf x\in\RR^l}\frac12\sum_{i=1}^l M_i x_i^2
 \quad\text{subject to}\quad x_i-x_j\ge1\quad (j\to i).
\end{equation}
Existence follows from acyclicity; strict convexity gives uniqueness, and common shifts imply $\sum_i M_i h_i=0$. With arrows reversed to follow the convention of \cite[Sec.~3.1]{hkkp}, this is precisely the weight grading of Haiden et al.\ for a directed acyclic graph, not a new optimization problem. Their continuous-flow results and Lam's filtration theorem \cite{lam} motivate the following discrete assertion.
\begin{conjecture}[Several connected blocks]\label{conj:blocks}
With the above hypotheses, for every positive start of \eqref{eq:generalSink}, the marginal error satisfies
\begin{equation}\label{eq:multiblock}
 \boxed{\displaystyle
  \|\bm\varrho(\mathbf w_k)-\bm\mu\|_1\sim\frac{\sum_i M_i |h_i|}{k}.}
\end{equation}
\end{conjecture}
For two blocks with only $O\to I$, the grading is $h_I=M_O/(M_I+M_O)$, $h_O=-M_I/(M_I+M_O)$. Hence $\sum_i M_i |h_i|=2M_I M_O/(M_I+M_O)=2/s$, exactly the proven coefficient in Corollary~\ref{cor:sink}. The direction of the inequalities is consistent with row log weights increasing at rate $h_i/k$ on block $i$: the exponent of the relative scale of a fading block is $h_j-h_i$, potentially with additional logarithmic factors. Formally, if $a_{ji}$ is the limiting $k$-scaled mass of a fading block $j\to i$, then the block log-weight update would give
\[
 M_i h_i=\sum_{j\to i}a_{ji}-\sum_{i\to j}a_{ij},\qquad
 a_{ji}\ge0,\qquad a_{ji}(h_i-h_j-1)=0.
\]
These are the optimality conditions for \eqref{eq:grading}; if the row-relative errors within each block are also asymptotically equal, then the residual coefficient is $-\mu_r h_i$ for row $r$ in block $i$. This suggests why \eqref{eq:multiblock} depends on the grading rather than individual entries. A proof for the discrete iteration, including possible additional logarithmic scales when active constraints have zero multipliers, remains open.

Independent experiments on five small graphs with three or four singleton blocks support \eqref{eq:multiblock}. At $k=10^5$, four coefficients agree to within $0.01\%$. For the four unit-mass blocks with edges $3\to1$, $4\to2$, $4\to1$, the prediction is $2$, while the measured values are $1.984998$ at $10^5$ and $1.986518$ at $2\cdot10^5$. The extra edge $4\to1$ is active but has zero multiplier in the grading, a setting in which slow corrections are plausible from the iterated-filtration theory of \cite{hkkp}. 

\end{document}